\documentclass{article}

\usepackage{
    amsfonts,
    amsmath,
    amssymb,
    amsthm,
    cancel,
    accents, 
    enumitem,
    float,
    graphicx,
    mathrsfs,
    shuffle,
    stmaryrd,
    subcaption,
    tikz,
    ytableau
}

\usepackage[margin=2cm]{geometry}

\setlist[enumerate]{label=\textup{(\arabic*)},ref=\arabic*}

\numberwithin{equation}{section}

\newtheorem{thm}{Theorem}[section]
\newtheorem{pro}[thm]{Proposition}
\newtheorem{crl}[thm]{Corollary}
\newtheorem{lem}[thm]{Lemma}

\theoremstyle{definition}

\newtheorem{exm}[thm]{Example}
\newtheorem{rem}[thm]{Remark}

\renewcommand{\operatorname}{\mathsf}

\title{Coxeter generalizations of uniform block permutation monoids and their deformations}

\author{
	Diego Arcis\footnote{Departamento de Matem\'aticas, Universidad de La Serena, Cisternas 1200 -- 1700000 La Serena, Chile (\texttt{diego.arcis@userena.cl}) - ORCID: \href{https://orcid.org/0000-0003-0027-9323}{0000-0003-0027-9323}.}
}

\date{}

\usepackage{hyperref}

\newcommand{\hide}[1]{}

\renewcommand{\ring}{\mathbb{K}}

\renewcommand{\b}{\operatorname{b}}

\newcommand{\B}{\mathcal{B}}
\newcommand{\C}{\mathcal{C}}
\newcommand{\D}{\mathcal{D}}
\newcommand{\J}{\mathcal{J}}
\newcommand{\R}{\mathcal{R}}
\renewcommand{\L}{\mathcal{L}}
\renewcommand{\H}{\mathcal{H}}

\newcommand{\CC}{\mathbb{C}}
\newcommand{\FF}{\mathbb{F}}
\newcommand{\NN}{\mathbb{N}}
\newcommand{\QQ}{\mathbb{Q}}
\newcommand{\ZZ}{\mathbb{Z}}
\renewcommand{\SS}{\mathbb{S}}

\newcommand{\bb}{\mathbf{b}}
\newcommand{\bg}{\mathbf{g}}
\newcommand{\bK}{\mathbf{K}}

\newcommand{\sym}{\mathfrak{S}}

\newcommand{\Psf}{\operatorname{P}}

\newcommand{\chr}{\operatorname{char}}
\renewcommand{\dim}{\operatorname{dim}}

\newcommand{\Aut}{\operatorname{Aut}}

\newcommand{\Bell}{\operatorname{Bell}}

\newcommand{\refeq}[1]{\stackrel{\eqref{#1}}{=}}

\newcommand{\Arm}{\mathrm{A}}
\newcommand{\Brm}{\mathrm{B}}
\newcommand{\Drm}{\mathrm{D}}
\newcommand{\Grm}{\mathrm{G}}
\newcommand{\Irm}{\mathrm{I}}

\newcommand{\Bsf}{\mathsf{B}}
\newcommand{\Dsf}{\mathsf{D}}

\newcommand{\sgn}{\operatorname{sgn}}

\renewcommand{\ker}{\operatorname{ker}}
\renewcommand{\neg}{\operatorname{neg}}

\newcommand{\tr}{\operatorname{tr}}

\begin{document}

\maketitle

\begin{abstract}
To every Coxeter system $(W,S)$ we associate an inverse monoid $U_W$ generalizing the monoid of uniform block permutations, together with a two-multiparameter Hecke-type deformation $HU_W(\bar{p},\bar{q})$ over an arbitrary commutative ring $\ring$ with unit. We show that the idempotent semilattice $P_W$ of $U_W$ is $W$-equivariantly isomorphic to the semilattice of finitely generated reflection subgroups of $W$, establish canonical normal forms, and classify Green's relations and maximal subgroups $\Omega_e$. We prove that $HU_W(\bar{p},\bar{q})$ is a free $\ring$-module of rank $|U_W|$; whenever the parameters $p_r$ admit conjugation-invariant square roots in $\ring^\times$, it is isomorphic to the monoid algebra $\ring\langle U_W\rangle$ and can be realized as a quotient of Marin's extended Iwahori--Hecke algebra. We also determine its semisimplicity over arbitrary fields. Finally, we give explicit combinatorial and structural descriptions of $P_W$, the $\D$-classes, the maximal subgroups $\Omega_e$, split semisimplicity, and cellularity for all remaining infinite families of finite Coxeter groups, namely types $\Brm_n$, $\Drm_n$, and $\Irm_2(m)$. In particular, we introduce marked $\Brm_n$-partitions to obtain a combinatorial model, exponential generating function, and recurrence for the type-$\Brm$ Bell numbers, and show that the submonoids of $U_W$ containing $W$ are not closed under union in type $\Brm_n$ for any $n\geq 2$.
\end{abstract}

\medskip{\small
}


\section*{Introduction}

The monoid of uniform block permutations on $[n]$, introduced by FitzGerald and Leech~\cite{FiLe98} and presented by generators and relations by FitzGerald~\cite{Fi03}, occupies a distinguished place at the intersection of inverse semigroup theory, diagram algebras, and the representation theory of the symmetric group. Its monoid algebra coincides with the \emph{party algebra}, a subalgebra of the partition algebra whose character theory was recently shown by Orellana, Saliola, Schilling, and Zabrocki~\cite{OrSaSchZa22} to be intimately connected with plethysms of Schur functions. More recently, the same authors proved that the intermediate submonoids between $\sym_n$ and the uniform block permutation monoid form a distributive lattice under union and intersection~\cite{OrSaSchZa25}.

In a parallel direction, Marin~\cite{Ma17} associated to every Coxeter system $(W,S)$ an extension $C_W(\bar{u})$ of the Iwahori--Hecke algebra motivated by Yokonuma--Hecke algebras and the braids-and-ties algebra. A central feature of $C_W(\bar{u})$ is its commutative subalgebra of idempotents, which is indexed by the finitely generated reflection subgroups of $W$ and thereby defines the \emph{Coxeter Bell numbers} $\Bell(W)$~\cite[Section~3.6]{Ma17}. In that work, Marin noted the lack of a combinatorial interpretation for $\Bell(\Brm_n)$ and pointed out that extending representation-theoretic results beyond type $\Arm_{n-1}$ requires understanding the normalizers of reflection subgroups in other Coxeter types~\cite[Section~3.7]{Ma17}.

The purpose of this paper is to introduce and develop a Coxeter-theoretic generalization of the uniform block permutation monoid and its multiparameter Hecke-type deformation for an \emph{arbitrary} Coxeter system $(W,S)$, and to carry out a complete structural, combinatorial, and representation-theoretic analysis across all classical and dihedral types.

\medskip
\noindent\textbf{The monoid $U_W$.}
In Section~\ref{102}, we define the monoid $U_W$ by generators $s\in S$ and idempotents $b_r$ for $r\in R$, where $R$ is the set of reflections of $W$, subject to the Coxeter relations on $S$, commutativity and idempotency of the $b_r$, the conjugation rule $sb_r=b_{srs}s$, and the absorption relation $b_ss=b_s$. We show that $U_W$ is an inverse monoid with group of units $W$ and idempotent semilattice $P_W$ in $W$-equivariant bijection with the collection of finitely generated reflection subgroups of $W$ (Propositions~\ref{002} and~\ref{008}, Remark~\ref{067}), recovering the uniform block permutation monoid in type $\Arm_{n-1}$ (Remark~\ref{049}). Using Dyer's theory of reflection subgroups~\cite{Dye90}, we obtain a canonical normal form for elements of $U_W$ indexed by minimal length coset representatives (Proposition~\ref{014}), deduce that $|U_W|=\sum_{e\in P_W}[W:W_e]$ when $W$ is finite (Corollary~\ref{017}), and show that reduced expressions in $P_W$ are connected purely by commutativity and the exchange relation $b_rb_{r'}=b_rb_{rr'r}$ (Proposition~\ref{029}).

In Subsection~\ref{103}, we completely characterize Green's relations $\L,\R,\H,\D,\J$ and the natural partial order on $U_W$. In particular, the $\D$-classes of $U_W$ correspond to $W$-conjugacy classes of finitely generated reflection subgroups (Proposition~\ref{018}), every submonoid of $U_W$ containing $W$ is a union of $\D$-classes (Remark~\ref{091}, extending~\cite[Lemma~5.1]{OrSaSchZa25}), and for each $e\in P_W$ we establish $N_W(e)=N_W(W_e)$ together with the semidirect product decomposition $N_W(W_e)=W_e\rtimes\Omega_e$, identifying the maximal subgroup $\H_e\simeq N_W(W_e)/W_e\simeq\Omega_e$ (Proposition~\ref{019} and Corollary~\ref{045}). Moreover, $\Omega_e$ acts by graph automorphisms on the Coxeter graph of $(W_e,S_e)$ (Proposition~\ref{048}). In Subsection~\ref{057}, Steinberg's representation theory of inverse monoids~\cite{St10,St16} yields the Artin--Wedderburn decomposition\[\ring\langle U_W\rangle\simeq\bigoplus_{e\in D} M_{n_e}(\ring\langle\Omega_e\rangle),\qquad n_e=[W:N_W(e)],\]over any field $\ring$ when $W$ is finite, with semisimplicity if and only if $\chr(\ring)\nmid |\Omega_e|$ for all $e\in D$.

\medskip
\noindent\textbf{The deformation $HU_W(\bar{p},\bar{q})$.}
In Section~\ref{104}, we introduce a two-multiparameter associative $\ring$-algebra $HU_W(\bar{p},\bar{q})$ over an arbitrary commutative ring $\ring$ with unit, depending on conjugation-invariant invertible parameters $\bar{p}=(p_r)_{r\in R}$ and $\bar{q}=(q_r)_{r\in R}$, which generalizes the party--Hecke algebra of type $\Arm_{n-1}$ studied in~\cite{PreArJu26}. After constructing a spanning set $\B$ indexed by the normal forms of $U_W$ (Theorem~\ref{039}), we prove that $HU_W(\bar{p},\bar{q})$ is a free $\ring$-module of rank $|U_W|$ with basis $\B$ (Theorem~\ref{054}). The proof constructs an explicit homomorphism from $HU_W(\bar{p})$ into a twisted monoid algebra over an auxiliary ring adjoining square roots of the $p_r$, followed by a triangularity argument with respect to the natural partial order on $P_W$.

Whenever the parameters $p_r$ admit conjugation-invariant square roots $x_r\in\ring^\times$, this construction descends to an explicit $\ring$-algebra isomorphism $HU_W(\bar{p},\bar{q})\simeq\ring\langle U_W\rangle$ (Corollary~\ref{056}), and simultaneously exhibits $HU_W(\bar{p})$ as the quotient of Marin's algebra $C_W(\bar{x})$~\cite[Section~3.1]{Ma17} by the absorption relations $H_sF_s=x_sF_s$ (Remark~\ref{112}). In Subsection~\ref{107}, we verify that $HU_W(\bar{p},\bar{q})$ specializes to $\ZZ\langle U_W\rangle$ at $p_r=q_r=1$ (Proposition~\ref{113}), establish semisimplicity over arbitrary fields of admissible characteristic without assuming square roots (Proposition~\ref{058}), while showing in type $\Arm_1$ that neither the square-root hypothesis in Corollary~\ref{056} nor perfection in Proposition~\ref{058}\eqref{069} can be dropped (Remark~\ref{114}), and identify the quotient modulo the ideal generated by $\{E_r\mid r\in R\}$ as a twisted deformation of $\ring\langle W\rangle$ (Proposition~\ref{064} and Corollary~\ref{066}).

\medskip
\noindent\textbf{Classical and dihedral types.}
In Section~\ref{108}, we determine the idempotent semilattice $P_W$, the $\D$-classes, and the maximal subgroups $\Omega_e$ explicitly for all remaining infinite families of finite Coxeter groups, directly addressing the normalizer and combinatorial questions raised in~\cite[Sections~3.6--3.7]{Ma17}:

\emph{Type $\Brm_n$ (Subsection~\ref{109}).} We introduce \emph{marked $\Brm_n$-partitions} and prove that they are in $W$-equivariant bijection with $P_W$ (Proposition~\ref{070}). This provides the combinatorial interpretation, exponential generating function, and recurrence for $\Bell(\Brm_n)$ (Corollary~\ref{082}). We classify the $\D$-classes and show that every maximal subgroup $\Omega_e$ is a direct product of symmetric and hyperoctahedral groups (Theorem~\ref{071}). Consequently, $\ring\langle U_W\rangle$ is split semisimple whenever $\chr(\ring)\nmid 2^nn!$ (Corollary~\ref{073}) and is cellular over any commutative ring $\ring$ with unit via Wilcox's criterion~\cite{Wi07} (Corollary~\ref{074}). We also show that, in contrast with type $\Arm_{n-1}$~\cite{OrSaSchZa25}, the submonoids of $U_W$ containing $W$ are not closed under union for any $n\geq2$ (Remark~\ref{115}).

\emph{Type $\Drm_n$ (Subsection~\ref{110}).} Restricting Proposition~\ref{070} recovers Marin's $\Drm_n$-partitions (Proposition~\ref{089}). We classify the $\D$-classes, identifying the splitting phenomenon of \emph{even-paired} $\Drm_n$-partitions via a sign-parity invariant $\pi(I)$, and determine all maximal subgroups $\Omega_e$, which involve explicit index-$2$ subgroups $K_e$ of products of hyperoctahedral groups (Theorem~\ref{090}).

\emph{Type $\Irm_2(m)$ (Subsection~\ref{111}).} We classify all reflection subgroups of the dihedral group $\Irm_2(m)$, obtaining the exact arithmetic formulas $|P_W|=1+\sigma_1(m)$ and $|U_W|=2m+\sigma_2(m)$ (Proposition~\ref{097}), classify all $\D$-classes and maximal subgroups (Theorem~\ref{098}), and give an elementary proof that $\ring\langle U_W\rangle$ is split semisimple whenever $\chr(\ring)\nmid 2m$ and $\zeta+\zeta^{-1}\in\ring$ for a primitive $m$-th root of unity $\zeta\in\bar{\ring}$ (Corollary~\ref{099}).
\medskip

\noindent\textbf{Notation.}
Throughout this paper, we set $\NN:=\{1,2,\ldots\}$ and $\NN_0:=\{0,1,\ldots\}$. For $n\in\NN_0$, we write $[n]:=\{1,\ldots,n\}$, with $[0]=\emptyset$, and $[n]_0:=\{0,1,\ldots,n\}$.

\section{The monoid $U_W$}\label{102}

In this section, we introduce the monoid $U_W$ attached to an arbitrary Coxeter system $(W,S)$ and establish its fundamental structural properties. We describe its idempotent semilattice $P_W$ in terms of finitely generated reflection subgroups of $W$, construct canonical normal forms for its elements, classify Green's relations and maximal subgroups, and record the resulting structure of the monoid algebra $\ring\langle U_W\rangle$.

Let $(W,S)$ be a Coxeter system with Coxeter matrix $(m_{s,t})$, and let $R=\{wsw^{-1}\mid s\in S,\,w\in W\}$ be its set of reflections. Consequently, $W$ is the Coxeter group presented by the generators $s\in S$, subject to the relations:
\begin{gather}\label{000}
s^2=1\quad\text{and}\quad(st)^{m_{s,t}}=1\quad\text{for all}\quad s,t\in S\quad\text{with }\quad m_{s,t}<\infty\,.
\end{gather}

Given $s,t\in S$ with $m_{s,t}<\infty$, we denote by $W_{s,t}$ the parabolic subgroup of $W$ generated by $\{s,t\}$, and we denote by $\omega_{s,t}$ the longest element of $W_{s,t}$ satisfying $\omega_{s,t}=\omega_{t,s}$ and $\omega_{s,t}^2=1$, specifically\[\omega_{s,t}=\begin{cases}
(st)^{\frac{m_{s,t}-1}{2}}s&\text{if }m_{s,t}\text{ is odd}\\(st)^{\frac{m_{s,t}}{2}}&\text{otherwise}.\end{cases}\]By~\eqref{000}, notice that $s\,\omega_{s,t}=\omega_{s,t}\,t$ when $m_{s,t}$ is odd, and $\omega_{s,t}\in Z(W_{s,t})$ when $m_{s,t}$ is even.\medskip

Let $U_W$ be the monoid presented by generators $s\in S$ satisfying~\eqref{000}, and generators $b_r$ with $r\in R$, subject to the following relations:
\begin{gather}
\label{001}b_r^2=b_r\,,\quad b_rb_{r'}=b_{r'}b_r\,,\quad sb_r=b_{srs}s\,,\quad\text{and}\quad b_ss=b_s\quad\text{for all}\quad s\in S\quad\text{and}\quad r,r'\in R.
\end{gather}
By iteratively applying the third relation in~\eqref{001}, any generator $b_r$ associated with a reflection $r=wsw^{-1}\in R\setminus S$ can be expressed in terms of the simple generators as $b_r=wb_sw^{-1}$. Consequently, the monoid $U_W$ is generated purely by the simple reflections $S$ and the simple idempotents $\{b_s\mid s\in S\}$. This allows us to reduce the defining relations of $U_W$, showing that most of the relations need only be postulated for the simple generators.
\begin{pro}\label{006}
The relations $b_r^2=b_r$ and $b_rb_{r'}=b_{r'}b_r$ are superfluous for $r,r'\in R\setminus S$. Consequently, $U_W$ admits a simplified presentation subject to relations~\eqref{000} together with the following relations\begin{equation}\label{007}b_s^2=b_s\,,\quad b_sb_r=b_rb_s\,,\quad sb_r=b_{srs}s\quad\text{and}\quad b_ss=b_s\,\quad\text{for all}\quad s\in S\quad\text{and}\quad r\in R.\end{equation}
\end{pro}
\begin{proof}
Given $r,r'\in R\setminus S$, there exist $s,t\in S$ and $u,w\in W$ such that $r=usu^{-1}$ and $r'=wtw^{-1}$. By iteratively applying the third identity in~\eqref{007}, we obtain $b_r=ub_su^{-1}$ and $b_{r'}=wb_tw^{-1}$. We evaluate\begin{gather*}b_r^2=ub_su^{-1}ub_su^{-1}=ub_s^2u^{-1}\refeq{007}ub_su^{-1}=b_r\,.\end{gather*}Again, by iteratively applying the third identity in~\eqref{007}, we have\[b_rb_{r'}=b_rwb_tw^{-1}=w(w^{-1}b_rw)b_tw^{-1}\refeq{007}wb_{w^{-1}rw}b_tw^{-1}\refeq{007}wb_tb_{w^{-1}rw}w^{-1}\refeq{007}wb_tw^{-1}b_r=b_{r'}b_r\,.\]
\end{proof}

The defining relations in~\eqref{001} lead to several non-trivial identities in $U_W$. In particular, we can deduce an absorption mechanism to arbitrary pairs of reflections and derive a modified braid-like relation.
\begin{lem}\label{015}
The following relations hold in $U_W$.
\begin{gather}
\label{003}b_r\,r=b_r\quad\text{for all}\quad r\in R\,;\\
\label{004}b_rb_{r'}=b_rb_{rr'r^{-1}}\quad\text{for all}\quad r,r'\in R\,;\\
\label{005}\underbrace{b_s\,tst\cdots}_{m_{s,t}}=\underbrace{tst\cdots\,b_x}_{m_{s,t}}\quad\text{for all}\quad s,t\in S\quad\text{such that}\quad m_{s,t}<\infty\,,
\end{gather}where $x=t$ if $m_{s,t}$ is odd, and $x=s$ if $m_{s,t}$ is even.
\end{lem}
\begin{proof}
For~\eqref{003}, we compute $b_r\,r=ub_su^{-1}usu^{-1}=ub_s\,su^{-1}\refeq{007}ub_su^{-1}=b_r$, where $r=usu^{-1}$ for some $s\in S$ and $u\in W$. For~\eqref{004}, since $r^{-1}=r$ for all $r\in R$, we have\[b_rb_{rr'r^{-1}}=b_rb_{rr'r}\refeq{001}b_rrb_{r'}r\refeq{001}b_rb_{r'}r\refeq{001}b_{r'}b_rr\refeq{001}b_{r'}b_r\refeq{001}b_rb_{r'}.\]For~\eqref{005}, let $w=s\,\omega_{s,t}=tst\cdots$ and observe that $\omega_{s,t}=sw=wx$, where $x=t$ if $m_{s,t}$ is odd, and $x=s$ if $m_{s,t}$ is even, which implies $s=wxw^{-1}$. By iteratively applying the third identity in~\eqref{001}, we obtain\[b_s=b_{wxw^{-1}}\refeq{001}tb_{twxw^{-1}t}t\refeq{001}tsb_{stwxw^{-1}ts}st\refeq{001}\cdots\refeq{001}wb_xw^{-1}.\]Therefore $b_sw=wb_x$, as required.
\end{proof}

We now show that the submonoid of $U_W$ generated by the idempotents $b_r$ forms a semilattice whose structure completely determines $U_W$. Furthermore, we establish the main structural properties of $U_W$.
\begin{pro}\label{002}
The submonoid $P_W$ of $U_W$ generated by the set $\{b_r\mid r\in R\}$ admits a presentation subject to the first two relations in~\eqref{001} together with relation~\eqref{004}. Furthermore, $U_W$ is isomorphic to the quotient of $P_W\rtimes W$ by the congruence generated by the relation $b_rr=b_r$, where the action of $W$ on $P_W$ is given by $w\cdot b_r=b_{wrw^{-1}}$.
\end{pro}
\begin{proof}
Let $\Psf$ be the monoid presented by generators $\b_r$ with $r\in R$, subject to the relations $\b_r^2=\b_r$, $\b_r\b_{r'}=\b_{r'}\b_r$, and $\b_r\b_{r'}=\b_r\b_{rr'r^{-1}}$. Since~\eqref{001} and~\eqref{004} hold in $U_W$, there is a surjective monoid homomorphism $\psi:\Psf\to P_W$ such that $\psi(\b_r)=b_r$. To prove that $\psi$ is injective, we first observe that the assignment $w\cdot \b_r=\b_{wrw^{-1}}$ defines an action of $W$ on $\Psf$ by monoid automorphisms. By Lemma~\ref{015}\eqref{004} and \cite[Corollary~2.4]{La98}, the monoid $U_W$ is isomorphic to the quotient of $\Psf\rtimes W$ by the congruence $\equiv$ generated by the relation $\b_rr\equiv\b_r$. We must check if this congruence induces any non-trivial relations within $\Psf$. Evaluating the product $\b_rr\b_{r'}$ yields\[\b_rr\b_{r'}=\b_r(r\cdot\b_{r'})r=\b_r\b_{rr'r}r=\b_{rr'r}\b_rr\equiv\b_{rr'r}\b_r=\b_r\b_{rr'r}=\b_r\b_{rr'r^{-1}}\,.\]On the other hand, applying the equivalence to the initial product gives $\b_rr\b_{r'}\equiv\b_r\b_{r'}=\b_r\b_{r'}$. Thus, the quotient forces $\b_r\b_{r'}\equiv\b_r\b_{rr'r}$, which is a defining relation of $\Psf$. Consequently, the congruence $\equiv$ only identifies pairs by absorbing elements of $W$ into their corresponding idempotents, and it does not induce any further relation on the submonoid $\Psf$. We conclude that $\psi$ is a monoid isomorphism and $P_W\simeq\Psf$.
\end{proof}

\begin{rem}
The presentation of $P_W$ in Proposition~\ref{002} coincides with that of the commutative subalgebra of idempotents inside the extended Iwahori--Hecke algebra $\C_W(\bar{u})$ introduced by Marin~\cite[Section~3.1]{Ma17}.
\end{rem}

Recall that a monoid $M$ is said to be \emph{inverse} if for each element $g\in M$ there exists a unique element $g^*\in M$, called the \emph{inverse} of $g$, such that $gg^*g=g$ and $g^*gg^*=g^*$~\cite[Chapter~5]{How95}.
\begin{pro}\label{008}
The following properties hold for the monoid $U_W$.
\begin{enumerate}
\item\label{009}For every $g\in U_W$, there exist unique idempotents $e_g,e_g'\in P_W$ such that $g=e_gw=we_g'$ for some $w\in W$.
\item\label{010}$E(U_W)=P_W$ is the monoid of idempotents of $U_W$.
\item\label{011}$U_W^\times=W$ is the group of units of $U_W$.
\item\label{012}$U_W$ is an inverse monoid; specifically, for any $g=e_gw$, its inverse is $g^*=w^{-1}e_g=e_g'w^{-1}$.
\end{enumerate}
\end{pro}
\begin{proof}
For~\eqref{009}, recall from Proposition~\ref{002} that $U_W$ is the quotient of $P_W\rtimes W$ by the congruence generated by the relation $b_r r=b_r$. Consequently, for any $g\in U_W$ there are $e_g\in P_W$ and $w\in W$ such that $g=e_gw$. To see that $e_g$ is unique, it suffices to check that the elementary transitions of the congruence generated by the relation $b_rr=b_r$ preserve the idempotent in $P_W\rtimes W$. Let $g=(e,u)$ and $g'=(e',v)$ be elements in $P_W\rtimes W$. Then\[g(b_r,r)g'=\big(eb_{uru^{-1}}((ur)\cdot e'),\,urv\big)\qquad\text{and}\qquad g(b_r,1)g'=\big(eb_{uru^{-1}}(u\cdot e'),\,uv\big).\]Setting $t=uru^{-1}$ and writing $u\cdot e'=b_{t_1}\cdots b_{t_k}$, we obtain\[eb_t((ur)\cdot e')=eb_t((tu)\cdot e')=eb_t(t\cdot b_{t_1}\cdots b_{t_k})=eb_tb_{tt_1t^{-1}}\cdots b_{tt_kt^{-1}}\refeq{004}eb_tb_{t_1}\cdots b_{t_k}=eb_t(u\cdot e').\]Hence, the quotient preserves the left idempotent, and so $e_g$ is unique; that is, if $g=e'w'$, then $e'=e_g$. Furthermore, we have $g=e_gw=we_g'$, where $e_g'=w^{-1}e_gw$; the uniqueness of $e_g'$ follows similarly from the relation $b_rr=b_r$ and the fact that $rb_r=b_{rrr^{-1}}r=b_rr$. For~\eqref{010}, the inclusion $P_W\subseteq E(U_W)$ is clear since $P_W$ is generated by commuting idempotents. To prove the reverse inclusion, consider $g=e_gw\in E(U_W)$. Then\[e_gw=g=g^2=(e_gw)^2=e_g(we_gw^{-1})w^2\,.\]Since $e_g(we_gw^{-1})\in P_W$, the uniqueness of the left idempotent established above implies $e_g=e_g(we_gw^{-1})$. Thus, $e_gw=e_gw^2$, or equivalently, $e_g=e_gw=g$. This proves that $E(U_W)=P_W$. For~\eqref{011}, it is immediate that $W\subseteq U_W^\times$ because $W$ is a subgroup of $U_W$. Conversely, let $g\in U_W^\times$, and let $h\in U_W$ be its inverse. Writing $g=e_gu$ and $h=e_hw$ for some $u,w\in W$, we obtain $1=gh=e_gue_hw=e_g(ue_hu^{-1})uw$. Hence, $e_g(ue_hu^{-1})=1$ in $P_W$, which implies $e_g=1$. Thus, $g=u\in W$. For~\eqref{012}, let $g=e_gw\in U_W$, and define $g^*=w^{-1}e_g$. Then
\[gg^*g=e_gww^{-1}e_ge_gw=e_ge_g^2w=e_gw=g\,,\quad\text{and}\quad g^*gg^*=w^{-1}e_ge_gww^{-1}e_g=w^{-1}e_g^2e_g=w^{-1}e_g=g^*\,.\]
This shows that $g^*$ is an inverse of $g$. By~\eqref{010} and the fact that $P_W$ is commutative, it follows that $U_W$ is an inverse monoid~\cite[Theorem~5.1.1]{How95}. 
\end{proof}

Our next goal is to provide a normal form for the elements of $U_W$. For any $e\in P_W$, let $W_e=\{w\in W\mid ew=e\}$ denote the stabilizer subgroup of $e$ under right multiplication.
\begin{lem}\label{013}
For every idempotent $e\in P_W$, the subgroup $W_e$ is generated by the set $R_e=\{r\in R\mid eb_r=e\}$. Moreover, if $e=b_{r_1}\cdots b_{r_k}$, then $W_e$ is finitely generated by $\{r_1,\ldots,r_k\}$.
\end{lem}
\begin{proof}
Let $G$ be the subgroup of $W$ generated by $R_e$. If $r\in R_e$, that is, $eb_r=e$, then $er=(eb_r)r=e(b_rr)=eb_r=e$. Hence, $R_e\subseteq W_e$, which implies $G\subseteq W_e$. Conversely, suppose $w\in W_e$, so that $ew=e$ in $U_W$. Because $U_W$ is defined as a quotient of $P_W\rtimes W$ by the congruence generated by the relation $b_rr=b_r$, the equality $ew=e$ means that the group element $w$ is absorbed by $e$ through a finite sequence of these relations. This implies there exists a factorization $w=r_1'\cdots r_m'$ in $W$, with $r_j'\in R$, such that $e$ contains each $b_{r_j'}$ as a factor; that is, $eb_{r_j'}=e$. Therefore, $r_j'\in R_e$ for all $j$, yielding $w\in G$. Thus, $W_e=G$.

Suppose that $e=b_{r_1}\cdots b_{r_k}$ and let $H=\langle r_1,\ldots,r_k \rangle$. We claim that if $b_{q_1}\cdots b_{q_h}$ is any other word representing $e$, then $H=\langle q_1,\ldots,q_h\rangle$. By Proposition~\ref{002}, any two word representatives of $e$ are connected by a finite sequence of elementary moves involving the first two relations in~\eqref{001} and the exchange relation~\eqref{004}. The relations in~\eqref{001} merely rearrange or duplicate generators, thereby leaving $H$ unchanged. For the exchange relation~\eqref{004}, observe that $\langle r,r'\rangle=\langle r,rr'r\rangle$ because $r=r^{-1}$. Thus, the claim holds. Now, for any $r\in R_e$, we have $e=eb_r$, which by the claim implies that $H=\langle r_1,\ldots,r_k,r\rangle$. Consequently, $r\in H$, yielding $R_e\subseteq H$. Therefore, $W_e=\langle R_e\rangle=H$.
\end{proof}

\begin{rem}\label{067}
By Lemma~\ref{013}, if $e=b_{r_1}\cdots b_{r_k}\in P_W$, then $W_e=\langle r_1,\ldots,r_k\rangle$. Conversely, by~\cite[Proposition~3.3]{Ma17} and~\eqref{004}, $\langle r_1,\ldots,r_k\rangle=\langle t_1,\ldots,t_m\rangle$ implies $b_{r_1}\cdots b_{r_k}=b_{t_1}\cdots b_{t_m}$. Moreover, $W_{wew^{-1}}=wW_ew^{-1}$ for all $w\in W$ and $e\in P_W$ because $wb_rw^{-1}=b_{wrw^{-1}}$. Consequently, the assignment $e\mapsto W_e$ is a $W$-equivariant bijection between $P_W$ and the collection of finitely generated reflection subgroups of $W$. 
\end{rem}

As shown in~\cite[Theorem~3.3(ii)]{Dye90}, any reflection subgroup $W'$ of $W$ can be equipped with a canonical generating set $\chi^{_{W,S}}(W')\subseteq R$ such that $(W',\chi^{_{W,S}}(W'))$ is a Coxeter system. More precisely,\begin{equation}\label{041}\chi^{_{W,S}}(W')=\{r\in W'\cap R\mid N^{_S}(r)\cap W'=\{r\}\},\quad\!\!\!\text{where}\!\!\quad N^{_S}(v)=\{t\in R\mid\ell(tv)<\ell(v)\}\quad\text{\cite[Definition~3.1]{Dye90}}.\end{equation}Moreover, $|\chi^{_{W,S}}(W')|$ is bounded above by the cardinality of any generating set of reflections for $W'$~\cite[Corollary~3.11(i)]{Dye90}. Applying this to the subgroup $W_e$, we obtain the following consequence.
\begin{crl}\label{040}
$W_e$ can be equipped with a canonical generating set $S_e=\chi^{_{W,S}}(W_e) \subseteq R$ such that $(W_e,S_e)$ is a Coxeter system. Furthermore, $|S_e|$ is bounded above by the cardinality of any generating set of reflections for $W_e$.
\end{crl}

Recall that for $u,w\in W$, we say that $u$ is a \emph{left divisor} of $w$, denoted $u\le_L w$, if $w=uv$ with $\ell(w)=\ell(u)+\ell(v)$ for some $v\in W$. A pair $(e,w)\in P_W\times W$ is called \emph{coprime} if there are no left divisors $u\in W_e\setminus\{1\}$ of $w$.
\begin{pro}[Normal form]\label{014}
For every $g\in U_W$, there exists a unique $w_g\in W$ of minimal length such that $(e_g,w_g)$ is coprime and $g=e_gw_g=w_ge_g'$.
\end{pro}
\begin{proof}
The set of elements $w\in W$ satisfying the equality $g=e_gw$ is exactly the right coset $W_{e_g}w$. Indeed, if $g=e_gw'$ for some $w'\in W$, then $e_gw=e_gw'$, which implies $e_g=e_gw'w^{-1}$; this means that $w'w^{-1}\in W_{e_g}$, and thus $w'=(w'w^{-1})w\in W_{e_g}w$. By Lemma~\ref{013}, $W_{e_g}$ is a subgroup of $W$ generated by reflections. Then, by \cite[Corollary~3.4(ii)]{Dye90}, the right coset $W_{e_g}w$ has a unique element $w_g$ of minimal length. Thus, $g=e_gw_g=w_ge_g'$. If $w_g$ had a left divisor $u\in W_{e_g}\setminus\{1\}$, we could write $w_g=uv$ with $\ell(w_g)=\ell(u)+\ell(v)$. But then $v=u^{-1}w_g\in W_{e_g}w_g$ would satisfy $\ell(v)=\ell(w_g)-\ell(u)<\ell(w_g)$, contradicting the minimality of $w_g$. Hence, $(e_g,w_g)$ is a coprime pair.
\end{proof}

\begin{crl}\label{017}
The monoid $U_W$ is finite if and only if $W$ is finite. In this case, its cardinality is given by\[|U_W|=\sum_{e\in P_W}[W:W_e]=\sum_{e\in P_W}\frac{|W|}{|W_e|}\,.\]
\end{crl}
\begin{proof}
If $U_W$ is finite, then its group of units $U_W^\times$ must also be finite, and this group is precisely $W$ by Proposition~\ref{008}\eqref{011}.

Conversely, if $W$ is finite, its set of reflections $R$ is also finite. The submonoid $P_W$ is generated by the finite set of idempotents $\{b_r\mid r\in R\}$. Because these generators commute and are idempotent, $P_W$ is finite. By Proposition~\ref{002}, $|U_W|\leq|P_W\rtimes W|=|P_W||W|$, which proves that $|U_W|$ is finite. By Proposition~\ref{014}, every element $g\in U_W$ can be uniquely written as $g=e_gw_g$, where $e_g\in P_W$ and $w_g$ is the unique minimal length representative of the right coset $W_{e_g}w_g$. This factorization establishes a bijection between the elements of $U_W$ and the disjoint union of the sets of right cosets $W_e\setminus W$ over all $e\in P_W$. For any fixed idempotent $e\in P_W$, the number of valid minimal length representatives $w$ such that $(e,w)$ forms a coprime pair is exactly the number of right cosets of the stabilizer subgroup $W_e$. This number is given by the index $[W:W_e]=\frac{|W|}{|W_e|}$. Summing these indices over all finitely many idempotents $e\in P_W$ yields the total cardinality of $U_W$, completing the proof.
\end{proof}

The \emph{length} of an idempotent $e\in P_W$, denoted by $\ell(e)$, is the minimal number $k$ such that $e=b_{r_1}\cdots b_{r_k}$ for some $r_1,\ldots,r_k\in R$, with the convention $\ell(1)=0$. In this case, $b_{r_1}\cdots b_{r_k}$ is called a \emph{reduced expression} for $e$. Note that reduced expressions are not unique; indeed, by~\eqref{004}, for any distinct $r,r'\in R$, $b_rb_{r'}$ and $b_rb_{rr'r}$ are both reduced expressions for the same element.
\begin{pro}\label{029}
Any two reduced expressions for the same idempotent in $P_W$ can be transformed into each other using only the commutativity relations $b_rb_{r'}=b_{r'}b_r$ and the exchange relations $b_rb_{r'}=b_rb_{r r' r}$.
\end{pro}
\begin{proof}
Let $u_1=b_{r_1}\cdots b_{r_k}$ and $u_2=b_{q_1}\cdots b_{q_k}$ be two reduced expressions for an idempotent $e\in P_W$. By Lemma~\ref{013}, the sets of reflections $I=\{r_1,\ldots,r_k\}$ and $J=\{q_1,\ldots,q_k\}$ both generate the same reflection subgroup $W_e$.

First, we claim that any subset $K=\{p_1,\ldots,p_m\}\subseteq R_e$ generating $W_e$ must have cardinality $m\geq k$. Let $e'=b_{p_1}\cdots b_{p_m}$. Since $p_i\in R_e$ for all $i$, we have $eb_{p_i}=e$, which yields $ee'=e$. Conversely, by Lemma~\ref{013}, we have $W_{e'}=\langle K\rangle=W_e$. Because the factors $r_1,\ldots, r_k$ of $e$ belong to $W_e=W_{e'}$, they are absorbed by $e'$, meaning $e'b_{r_i}=e'$, which yields $e'e=e'$. Consequently, we obtain $e=ee'=e'e=e'$. Thus, $b_{p_1}\cdots b_{p_m}$ is an expression for $e$ of length $m$. Because $k=\ell(e)$, it follows that $m\geq k$.

By Corollary~\ref{040} and our previous claim, we immediately obtain $|S_e|=k$. Now, by \cite[Proposition~3.7 and (3.9)]{Dye90}, $I$ can be transformed into $S_e$ through a finite sequence of elementary conjugations, where each step replaces a pair of reflections $\{r,r'\}\subset I$ with the pair $\{r,rr'r\}$. In the monoid $P_W$, this corresponds to first using the commutativity relations to make the generators $b_r$ and $b_{r'}$ adjacent in $e$, and then applying the exchange relation $b_rb_{r'}=b_rb_{rr'r}$. Since $\langle r,r'\rangle=\langle r,rr'r\rangle$, at any step we obtain a generating set of reflections for $W_e$. By our previous claim, we can never obtain a generating set of cardinality strictly less than $k$, which guarantees that we never apply the idempotency relation $b_r^2=b_r$. By symmetric reasoning, we can transform $J$ into $S_e$. Since the exchange relation is its own inverse, the sequence of transformations is completely reversible, implying that $I$ can be transformed into $J$. This means that $u_1$ can be transformed into $u_2$ through a finite number of applications of the commutativity relations $b_rb_{r'}=b_{r'}b_r$ and the exchange relations $b_rb_{r'}=b_rb_{r r' r}$.
\end{proof}

\begin{rem}[Type $\Arm$]\label{049}
Let $(W,S)$ be the Coxeter system of type $\Arm_{n-1}$, so that $W=\sym_n$ is the symmetric group and $S=\{s_1,\ldots,s_{n-1}\}$ is the standard generating set of simple transpositions $s_i=(i, i+1)$. In this case, the set of reflections $R$ consists of all transpositions $s_{i,j}=(i, j)$ for $i,j\in[n]$ with $i<j$~\cite[Subsection~2.1]{BjBr05}.

Recall that a \emph{set partition} of $[n]$ is a collection of pairwise disjoint non-empty subsets, called \emph{blocks}, whose union is $[n]$. For set partitions $I$ and $J$, we write $I\preceq J$ if every block of $I$ is contained in a block of $J$. This relation endows the set partitions of $[n]$ with a lattice structure, whose join operation defines the \emph{monoid of set partitions} of $[n]$~\cite[Theorem~2.9]{DaPr02}. For $i,j\in[n]$ with $i<j$, let $e_{i,j}$ denote the set partition whose only non-singleton block is $\{i,j\}$. A \emph{uniform block permutation} of $[n]$ is a bijection $\sigma:I\to J$ between set partitions $I$ and $J$ of $[n]$ such that $|\sigma(B)|=|B|$ for all $B\in I$. Under composition of partial bijections, these elements form the \emph{monoid of uniform block permutations} on $[n]$~\cite{FiLe98}.

In this setting, the semilattice $P_W$ is isomorphic to the monoid of set partitions of $[n]$, and $U_W$ is isomorphic to the monoid of uniform block permutations on $[n]$. Indeed, by~\cite[Theorem~2]{Fi03}, the monoid of set partitions of $[n]$ admits a presentation with generators $e_{i,j}$ subject to idempotency, commutativity, and $e_{i,j}e_{i,k}=e_{i,j}e_{j,k}=e_{i,k}e_{j,k}$. Since $s_{i,j}s_{j,k}s_{i,j}=s_{i,k}$ and $s_{j,k}s_{i,j}s_{j,k}=s_{i,k}$ in $W$, relation~\eqref{004} specializes to $b_{i,j}b_{i,k}=b_{i,j}b_{j,k}=b_{i,k}b_{j,k}$. Together with Proposition~\ref{002}, this shows that the assignment $b_{i,j}\mapsto e_{i,j}$ defines a monoid isomorphism between $P_W$ and the monoid of set partitions of $[n]$. Under this identification, \cite[Proposition~3.1]{PreArJu26} ensures that the monoid of uniform block permutations is isomorphic to the quotient of the semidirect product $P_W\rtimes\sym_n$, with action $w\cdot e_{i,j}=e_{w(i),w(j)}=e_{ws_{i,j}w^{-1}}$, by the congruence generated by $b_ss=b_s$ for all $s\in S$. This matches the presentation of $U_W$ in Proposition~\ref{002}.
\end{rem}

\subsection{Green's relations}\label{103}

In this subsection, we characterize Green's relations for the inverse monoid $U_W$. Recall that Green's relations on a monoid $M$ are the equivalence relations defined as follows:\[\L=\{(g,h)\mid Mg=Mh\},\quad\R=\{(g,h)\mid gM=hM\},\quad\J=\{(g,h)\mid MgM=MhM\},\quad\H=\L\cap\R,\quad\D=\L\vee\R,\]where $\L\vee\R$ denotes the smallest equivalence relation containing $\L\cup\R$~\cite[Chapter~2]{How95}. Given $E\in\{\L,\R,\J,\H,\D\}$, if $g,h\in M$ satisfy $(g,h)\in E$, we say that $g$ and $h$ are \emph{$E$-equivalent} and write $g\equiv_Eh$. The classes in $M/E$ are called \emph{$E$-classes}, and the $E$-class of an element $g\in M$ is denoted by $E_g$.\medskip

Since $U_W$ is an inverse monoid, it is known that every $\L$-class and every $\R$-class contains exactly one idempotent; specifically, we have the following result.

\begin{lem}\label{016}
Two elements $g,h\in U_W$ are $\L$-equivalent (resp. $\R$-equivalent, resp. $\H$-equivalent) if and only if $e_g'=e_h'$ (resp. $e_g=e_h$, resp. $e_g=e_h$ and $e_g'=e_h'$). Consequently,\[\L_g=\{h\in U_W\mid e_h'=e_g'\},\quad\R_g=\{h\in U_W\mid e_h=e_g\},\quad\text{and}\quad\H_g=\{h\in U_W\mid e_h=e_g\text{ and }e_h'=e_g'\}.\]In particular, we have $g\equiv_\L e_g'$ and $g\equiv_\R e_g$ for all $g\in U_W$.
\end{lem}
\begin{proof}
By~\cite[Proposition~5.1.2]{How95}, we have $g\equiv_\L h$ if and only if $g^*g=h^*h$, and $g\equiv_\R h$ if and only if $gg^*=hh^*$. Thus, by Proposition~\ref{008}\eqref{012}, we have $g\equiv_\L h$ if and only if\[e_g'=(e_g'w_g^{-1})(w_ge_g')=g^*g=h^*h=(e_h'w_h^{-1})(w_he_h')=e_h'.\]Similarly, we have $g\equiv_\R h$ if and only if\[e_g=(e_gw_g)(w_g^{-1}e_g)=gg^*=hh^*=(e_hw_h)(w_h^{-1}e_h)=e_h.\]The last assertion follows immediately from the fact that $\H=\L\cap\R$.
\end{proof}

\begin{pro}\label{018}
Two elements $g,h\in U_W$ are $\D$-equivalent if and only if there exists $u\in W$ such that $ue_g=e_hu$. Consequently,\[\D_g=\{h\in U_W\mid e_h=ue_gu^{-1}\text{ for some }u\in W\}.\]In particular, $\D_g=\D_{e_g}$, and every $\D$-class of $U_W$ contains at least one idempotent.
\end{pro}
\begin{proof}
By Lemma~\ref{016}, we have $g\equiv_\R e_g$ and $h\equiv_\R e_h$. Since $\R\subseteq\D$, it follows that $g\equiv_\D e_g$ and $h\equiv_\D e_h$. Consequently, $g\equiv_\D h$ if and only if $e_g\equiv_\D e_h$. By~\cite[Proposition~5.1.2(4)]{How95}, $e_g\equiv_\D e_h$ holds if and only if there exists $x\in U_W$ such that $xx^*=e_g$ and $x^*x=e_h$. Suppose such an element $x\in U_W$ exists. By Proposition~\ref{008}\eqref{012}, we have $e_x=xx^*=e_g$ and $e_x'=x^*x=e_h$. Recalling that $e_xw_x=w_xe_x'$, we obtain $ue_g=e_hu$, where $u=w_x^{-1}\in W$. Conversely, if $ue_g=e_hu$ for some $u\in W$, then the element $x=e_gu^{-1}\in U_W$ satisfies $xx^*=e_gu^{-1}ue_g=e_g$ and $x^*x=ue_ge_gu^{-1}=e_h$, which proves that $e_g\equiv_\D e_h$, and hence $g\equiv_\D h$.
\end{proof}

\begin{rem}\label{091}
Every submonoid $M$ of $U_W$ containing $W$ is a union of $\D$-classes of $U_W$, extending~\cite[Lemma~5.1]{OrSaSchZa25}. Indeed, if $g=e_gw_g\in M$, then $e_g=gw_g^{-1}\in M$ because $w_g\in W$. For any $h\in\D_g$, Propositions~\ref{008} and~\ref{018} give $h=e_hw_h=ue_gu^{-1}w_h$ for some $u\in W$, and since $w_h\in W$, we obtain $h\in M$. Thus, $\D_g\subseteq M$.
\end{rem}

For any idempotent $e\in P_W$, its $\H$-class $\H_e$ forms a maximal subgroup of $U_W$ with identity $e$~\cite[Corollary~2.2.6]{How95}. The structure of these subgroups is crucial for understanding the representation theory of the monoid $U_W$.
\begin{pro}\label{019}
For every idempotent $e\in P_W$, let $N_W(e)=\{w\in W\mid ew=we\}$ be the stabilizer of $e$ under conjugation. Then the maximal subgroup $\H_e$ is isomorphic to the quotient group $N_W(e)/W_e$.
\end{pro}
\begin{proof}
By Lemma~\ref{016}, the $\H$-class of $e$ is given by $\H_e=\{g\in U_W\mid e_g=e\text{ and }e_g'=e\}$. Consider the map $\varphi:N_W(e)\to\H_e$ defined by $\varphi(w)=ew$. Since the elements of $N_W(e)$ commute with $e$, for any $u,v\in N_W(e)$, we have $\varphi(uv)=euv=e^2uv=(eu)(ev)=\varphi(u)\varphi(v)$. Furthermore, the left and right idempotents of $\varphi(w)$ are exactly $e$, ensuring that $\varphi(w)\in\H_e$. Hence, the map $\varphi$ is a well-defined monoid homomorphism. To see that $\varphi$ is surjective, observe that for any $g\in\H_e$, Lemma~\ref{016} implies that $e_g=e=e_g'$, and then $ew_g=e_gw_g=g=w_ge_g'=w_ge$, meaning $w_g\in N_W(e)$. Thus $g=\varphi(w_g)$. Finally, the kernel of $\varphi$ consists of those $w\in N_W(e)$ such that $\varphi(w)=e$, which means $ew=e$; that is, $\ker(\varphi)$ is exactly $W_e$. By the first isomorphism theorem, we conclude that $\H_e\simeq N_W(e)/W_e$.
\end{proof}

\hide{
Note that for any $u\in W$, conjugation by $u$ defines an inner automorphism of $W$, which implies that $(W,uSu^{-1})$ is another Coxeter system. In particular, $\ell_u(w)=\ell(u^{-1}wu)$ for all $w\in W$, where $\ell_u$ denotes the length function of $(W,uSu^{-1})$.
\begin{lem}
For any reflection subgroup $W'$ of $W$ and any $u\in N_W(W')$, we have $\chi^{_{W,uSu^{-1}}}(W')=u\chi^{_{W,S}}(W')u^{-1}$. In particular, $\chi^{_{W,uSu^{-1}}}(W_e)=uS_eu^{-1}$ for all $u\in N_W(W_e)$.
\end{lem}
\begin{proof}
For any reflection $r\in R$, we have\[\begin{array}{rclll}
N^{_{uSu^{-1}}}(r)&=&\{t\in R\mid\ell_u(rt)<\ell_u(r)\}&=&\{t\in R\mid\ell(u^{-1}rtu)<\ell(u^{-1}ru)\}\\
&&&=&\{t\in R\mid\ell(u^{-1}ru\,u^{-1}tu)<\ell(u^{-1}ru)\}\\
&&&=&\{t\in R\mid u^{-1}tu\in N^{_S}(u^{-1}ru)\}\,\,\,\,\,=\,\,\,\,\,uN^{_S}(u^{-1}ru)u^{-1}.
\end{array}\]By definition, we have\[\begin{array}{rcl}
\chi^{_{W,uSu^{-1}}}(W')&=&\{r\in W'\cap R\mid N^{_{uSu^{-1}}}(r)\cap W'=\{r\}\}\\&=&\{r\in W'\cap R\mid(uN^{_{S}}(u^{-1}ru)u^{-1})\cap(uW'u^{-1})=\{r\}\}\\
&=&\{r\in W'\cap R\mid u(N^{_{S}}(u^{-1}ru)\cap W')u^{-1}=\{r\}\}\\
&=&\{r\in W'\cap R\mid N^{_{S}}(u^{-1}ru)\cap W'=\{u^{-1}ru\}\}\\
&=&\{r\in W'\cap R\mid u^{-1}ru\in\chi^{_{W,S}}(W')\}\,\,\,\,\,=\,\,\,\,\,u\chi^{_{W,S}}(W')u^{-1},\end{array}\]which concludes the proof.
\end{proof}
}

\begin{lem}\label{042}
Let $W'$ be a reflection subgroup of $W$.
\begin{enumerate}
\item\label{043}Let $u\in W$ be the unique element of minimal length in the right coset $W'u$~\cite[Corollary~3.4(ii)]{Dye90}. Then for any $w\in W'$, we have $N^{_S}(wu)\cap W'=N^{_S}(w)\cap W'$.
\item\label{044}The set $\Omega=\{x\in N_W(W')\mid N^{_S}(x)\cap W'=\emptyset\}$ defines a subgroup of $N_W(W')$ such that $N_W(W')=W'\rtimes\Omega$.
\end{enumerate}
\end{lem}
\begin{proof}
\eqref{043}~For any $v\in W$, define $N_{^S}(v)=\sum_{r\in R}m_r(v)r\in\FF_2[W]$, where $m_r(v)=1$ if $r\in N^{_S}(v)$ and $m_r(v)=0$ otherwise~\cite[Lemma~4.3]{Dye90}. Consequently, $N^{_S}(v)=\{r\in R\mid m_r(v)=1\}$. By~\cite[Corollary~3.4(ii)]{Dye90}, $m_r(wu)=m_r(w)$ for all $r\in W'\cap R$. Therefore, $N^{_S}(wu)\cap W'=\{r\in W'\cap R \mid m_r(wu)=1\}=\{r\in W'\cap R\mid m_r(w)=1\}=N^{_S}(w)\cap W'$.

\eqref{044}~By~\cite[Lemma~4.3 and Definition~2.1(i)]{Dye90}, $N_{^S}(xy)=N_{^S}(x)+xN_{^S}(y)x^{-1}$ for all $x,y\in\Omega$. As mentioned in~\cite[Section~4]{Dye90}, addition for $N_{^S}$ translates to symmetric difference for $N^{_S}$. Thus,\begin{equation}\label{046}N^{_S}(xy)=(N^{_S}(x)\cup xN^{_S}(y)x^{-1})\setminus(N^{_S}(x)\cap xN^{_S}(y)x^{-1}).\end{equation}Since intersection distributes over symmetric difference and $x\in N_W(W')$, intersecting with $W'$ yields\[\begin{array}{rcl}N^{_S}(xy)\cap W'&=&((N^{_S}(x)\cap W')\cup(xN^{_S}(y)x^{-1}\cap W'))\setminus((N^{_S}(x)\cap W')\cap(xN^{_S}(y)x^{-1}\cap W'))\\
&=&((N^{_S}(x)\cap W')\cup x(N^{_S}(y)\cap x^{-1}W'x)x^{-1})\setminus((N^{_S}(x)\cap W')\cap x(N^{_S}(y)\cap x^{-1}W'x)x^{-1})\\
&=&((N^{_S}(x)\cap W')\cup x(N^{_S}(y)\cap W')x^{-1})\setminus((N^{_S}(x)\cap W')\cap x(N^{_S}(y)\cap W')x^{-1})\,\,\,\,=\,\,\,\,\emptyset,
\end{array}\]which proves that $xy\in\Omega$. Since inversion preserves the length, notice that\[N^{_S}(x^{-1})=\{t\in R\mid\ell(tx^{-1})<\ell(x^{-1})\}=\{t\in R\mid\ell(xt)<\ell(x)\}=\{t\in R\mid \ell(rx)<\ell(x),\,r=xtx^{-1}\}=x^{-1}N^{_S}(x)x.\]Hence, $N^{_S}(x^{-1})\cap W'=x^{-1}N^{_S}(x)x\cap W'=x^{-1}(N^{_S}(x)\cap xW'x^{-1})x=x^{-1}(N^{_S}(x)\cap W')x=\emptyset$, which proves that $x^{-1}\in\Omega$. Therefore $\Omega$ is a subgroup of $N_W(W')$.

Let $v\in N_W(W')$ and let $u\in W$ be the unique element of minimal length in $W'v=W'u$~\cite[Corollary~3.4(ii)]{Dye90}. Hence, $v=wu$ for some $w\in W'$. Since $uW'u^{-1}=w^{-1}vW'v^{-1}w=w^{-1}W'w=W'$, we have $u\in N_W(W')$. Applying~\eqref{043} to $u$ with $w=1$, we obtain $N^{_S}(u)\cap W'=N^{_S}(1)\cap W'=\emptyset$. Therefore, $u\in\Omega$, which proves $v=wu\in W'\Omega$ and yields $N_W(W')=W'\Omega$. Finally, let $y\in W'\cap\Omega$. By definition of $\Omega$, we have $N^{_S}(y)\cap W'=\emptyset$. By~\cite[Lemma~2.3(ii) and Theorem~3.3(ii)]{Dye90}, the length of $y$ in $W'$ is $|N^{_S}(y)\cap W'|=0$, which implies $y=1$. Therefore, $W'\cap\Omega=\{1\}$, concluding the proof that $N_W(W')=W'\rtimes\Omega$.
\end{proof}

\begin{crl}\label{045}
For every idempotent $e\in P_W$, we have $N_W(e)=N_W(W_e)$, and the maximal subgroup $\H_e$ is isomorphic to $N_W(W_e)/W_e$ and to the subgroup $\Omega_e$ of $N_W(W_e)$ defined by
\[\Omega_e=\{x\in N_W(W_e)\mid N^{_S}(x)\cap W_e=\emptyset\}.\]
\end{crl}
\begin{proof}
By Remark~\ref{067}, the map $e\mapsto W_e$ is injective and satisfies $W_{wew^{-1}}=wW_ew^{-1}$ for all $w\in W$. Thus $wew^{-1}=e$ if and only if $wW_ew^{-1}=W_e$, meaning that $N_W(e)=N_W(W_e)$. By Lemma~\ref{042}\eqref{044}, $N_W(W_e)=W_e\rtimes\Omega_e$, so $N_W(W_e)/W_e\simeq\Omega_e$. Combining this with Proposition~\ref{019} yields $\H_e\simeq N_W(e)/W_e=N_W(W_e)/W_e\simeq\Omega_e$.
\end{proof}

\begin{pro}\label{048}
For every idempotent $e\in P_W$, the group $\Omega_e$ acts by graph automorphisms on the Coxeter graph $\Gamma_e$ of $(W_e,S_e)$. Consequently, if $\Gamma_e$ decomposes into connected components as $(m_1\Gamma_1)\sqcup\cdots\sqcup(m_k\Gamma_k)$, where the $\Gamma_i$ are pairwise non-isomorphic, there is a group homomorphism\[\Omega_e\to(\Aut(\Gamma_1)\wr\sym_{m_1})\times\cdots\times(\Aut(\Gamma_k)\wr\sym_{m_k}).\]
\end{pro}
\begin{proof}
Let $\ell_e:W_e\to\NN_0$ be the length function of $(W_e,S_e)$. By~\cite[Lemma~2.3(ii)~and~Theorem~3.3(ii)]{Dye90}, $\ell_e(u)=|N^{_S}(u)\cap W_e|$ for all $u\in W_e$. By definition, every $x\in\Omega_e$ satisfies $x\in N_W(W_e)$ and $N^{_S}(x)\cap W_e=\emptyset$. Hence, for any $u\in W_e$, we have\begin{equation}\label{047}\begin{array}{rcl}
N^{_S}(xu)\cap W_e&\refeq{046}&((N^{_S}(x)\cup xN^{_S}(u)x^{-1})\setminus(N^{_S}(x)\cap xN^{_S}(u)x^{-1}))\cap W_e\\[0.1cm]
&=&((N^{_S}(x)\cap W_e)\cup(xN^{_S}(u)x^{-1}\cap W_e))\setminus((N^{_S}(x)\cap W_e)\cap(xN^{_S}(u)x^{-1}\cap W_e))\\[0.1cm]
&=&xN^{_S}(u)x^{-1}\cap W_e\,\,\,\,\,=\,\,\,\,\,x(N^{_S}(u)\cap x^{-1}W_ex)x^{-1}\,\,\,\,\,=\,\,\,\,\,x(N^{_S}(u)\cap W_e)x^{-1}.
\end{array}\end{equation}Thus, conjugation by $x$ preserves the length of elements in $(W_e,S_e)$, indeed, since $x^{-1}\in\Omega_e$, we obtain\[\begin{array}{rcl}
\ell_e(xux^{-1})&=&|N^{_S}(xux^{-1})\cap W_e|\\[-0.04cm]
&\refeq{046}&|((N^{_S}(xu)\cup xuN^{_S}(x^{-1})(xu)^{-1})\setminus(N^{_S}(xu)\cap xuN^{_S}(x^{-1})(xu)^{-1}))\cap W_e|\\[0.1cm]
&=&|((N^{_S}(xu)\cap W_e)\cup(xuN^{_S}(x^{-1})(xu)^{-1}\cap W_e))\setminus((N^{_S}(xu)\cap W_e)\cap(xuN^{_S}(x^{-1})(xu)^{-1}\cap W_e))|\\[0.1cm]
&=&|((N^{_S}(xu)\cap W_e)\cup xu(N^{_S}(x^{-1})\cap W_e)(xu)^{-1})\setminus((N^{_S}(xu)\cap W_e)\cap xu(N^{_S}(x^{-1})\cap W_e)(xu)^{-1})|\\[-0.04cm]
&=&|N^{_S}(xu)\cap W_e|\,\,\,\,\refeq{047}\,\,\,|x(N^{_S}(u)\cap W_e)x^{-1}|\,\,\,\,\,=\,\,\,\,\,|N^{_S}(u)\cap W_e|\,\,\,\,\,=\,\,\,\,\,\ell_e(u).
\end{array}\]Now, since the elements in $S_e$ are precisely the elements of length $1$, that is, $\ell_e^{-1}(\{1\})=S_e$, it follows that $xS_ex^{-1}=S_e$. This means that conjugation by $x$ permutes the vertices of $\Gamma_e$. Furthermore, since conjugation by $x$ is a group automorphism, it preserves the order of the elements, indeed $(xux^{-1})^m=xu^mx^{-1}$. Thus, for any $s,t\in S_e$, it follows that $|st|=|xstx^{-1}|=|xsx^{-1}\,xtx^{-1}|$, which implies $m_{xsx^{-1},xtx^{-1}}=m_{s,t}$. Therefore, conjugation by $x$ induces a group action $\Omega_e\to\Aut(\Gamma_e)$. By~\cite[Theorem~14.5~and~Theorem~14.6]{Har88}, we have $\Aut(\Gamma_e)=\Aut(m_1\Gamma_1)\times\cdots\times\Aut(m_k\Gamma_k)$, where $\Aut(m_i\Gamma_i)=\Aut(\Gamma_i)\wr\sym_{m_i}$ for each $i\in[k]$, which proves the result.
\end{proof}

\begin{rem}[Type $\Arm$]\label{051}
In the setting of Remark~\ref{049}, let $e\in P_W$ be an idempotent corresponding to a set partition $I$ of $[n]$, and suppose that the distinct sizes of the blocks of $I$ occur with multiplicities $m_1,\ldots,m_k$. As shown in~\cite[Proposition~3.2(1)]{OrSaSchZa22}, the maximal subgroup $\Omega_e \simeq \H_e$ is given by $\Omega_e \simeq \sym_{m_1}\times\cdots\times\sym_{m_k}$.
\end{rem}

As $U_W$ is an inverse monoid, it can be endowed with a natural invariant partial order relation given by $g\preceq h$ if and only if $g=eh$ for some $e\in P_W$~\cite[Section~5.2]{How95}. In particular, when restricted to the idempotent semilattice $P_W$, this relation becomes the natural partial order $e\preceq e'$ if and only if $e=ee'$.
\begin{lem}\label{020}
Two elements $g,h\in U_W$ satisfy $g\preceq h$ if and only if $e_g\preceq e_h$ and $w_gw_h^{-1}\in W_{e_g}$.
\end{lem}
\begin{proof}
Suppose that $g\preceq h$. By definition, there exists an idempotent $d\in P_W$ such that $g=dh=de_hw_h$. Since $de_h$ is an idempotent, Proposition~\ref{008}\eqref{009} implies that $e_g=de_h$. Multiplying by $e_h$ on the right yields $e_ge_h=de_h^2=de_h=e_g$, which means $e_g\preceq e_h$. Furthermore, we have $e_gw_g=g=dh=de_hw_h=e_gw_h$, or equivalently, $e_g(w_gw_h^{-1})=e_g$, which implies $w_gw_h^{-1}\in W_{e_g}$. Conversely, suppose that $e_g\preceq e_h$ and $w_gw_h^{-1}\in W_{e_g}$. The latter condition implies $e_g(w_gw_h^{-1})=e_g$, which is equivalent to $e_gw_g=e_gw_h$. Since $e_g\preceq e_h$, we know that $e_ge_h=e_g$. Therefore, we can write $g=e_gw_g=e_gw_h=e_ge_hw_h=e_gh$, which implies $g\preceq h$.
\end{proof}

\begin{pro}\label{021}
Two elements $g,h\in U_W$ are $\J$-equivalent if and only if there exist $u,v\in W$ such that $e_g \preceq ue_hu^{-1}$ and $e_h \preceq ve_gv^{-1}$.
\end{pro}
\begin{proof}
By Lemma~\ref{016}, we have $g\equiv_\R e_g$ and $h\equiv_\R e_h$. Since $\R\subseteq\J$, it follows that $g\equiv_\J e_g$ and $h\equiv_\J e_h$. Consequently, $g\equiv_\J h$ if and only if $e_g\equiv_\J e_h$. By definition of the $\J$-relation, this holds if and only if $e_g\in U_We_hU_W$ and $e_h\in U_We_gU_W$. Suppose $e_g\in U_We_hU_W$. Then there exist $a,b\in U_W$ such that $e_g=ae_hb$. By~\cite[Corollary~5.1.3]{How95} and the fact that $e_g$ is an idempotent, we have $e_g=e_g^*e_g=(ae_hb)^*(ae_hb)=b^*e_h(a^*a)e_hb=b^*a^*ae_hb$. Note that $d=a^*ae_h\preceq e_h$ because $de_h=a^*ae_h^2=d$. Then, by Proposition~\ref{008}\eqref{012}, we have\[e_g=b^*db\preceq b^*e_hb=(e_{b^*}w_{b^*})e_h(w_{b^*}^{-1}e_{b^*})=e_{b^*}(w_{b^*}e_hw_{b^*}^{-1})e_{b^*}=e_{b^*}(w_{b^*}e_hw_{b^*}^{-1})\preceq w_{b^*}e_hw_{b^*}^{-1}.\]Therefore, $e_g\preceq ue_hu^{-1}$ where $u=w_{b^*}\in W$. A symmetric argument shows that $e_h\in U_We_gU_W$ implies the existence of $v\in W$ such that $e_h\preceq ve_gv^{-1}$. Conversely, suppose there exist $u,v\in W$ such that $e_g\preceq ue_hu^{-1}$ and $e_h\preceq ve_gv^{-1}$. These conditions imply $e_g=e_g(ue_hu^{-1})\in U_We_hU_W$ and $e_h=e_h(v e_g v^{-1})\in U_We_gU_W$. Therefore, $e_g$ and $e_h$ are $\J$-equivalent, which concludes the proof.
\end{proof}

\subsection{The monoid algebra of $U_W$}\label{057}

By Proposition~\ref{008}, $U_W$ is an inverse monoid with semilattice of idempotents $P_W$. Recall from Proposition~\ref{018} that each $\D$-class of $U_W$ contains at least one idempotent; thus, we can choose a transversal $D\subseteq P_W$ containing exactly one idempotent from each $\D$-class of $U_W$. For each $e\in D$, the maximal subgroup $\H_e$ is isomorphic to $\Omega_e$ by Corollary~\ref{045}. Consequently, if $\ring$ is a commutative ring with unit and $(P_W,\preceq)$ satisfies the descending chain condition, by \cite[Corollary~7.37]{St10} there is a bijection between simple $\ring\langle U_W\rangle$-modules and pairs $(e,V)$, where $e\in D$ and $V$ is a simple $\ring\langle\Omega_e\rangle$-module. Moreover, the corresponding simple $\ring\langle U_W\rangle$-module is finite-dimensional if and only if $\D_e\cap P_W$ is finite and $V$ is finite-dimensional.

In particular, if $W$ is finite, then by Corollary~\ref{017} the monoid $U_W$ is finite, and hence $(P_W,\preceq)$ vacuously satisfies the descending chain condition. In this case, for any field $\ring$, \cite[Corollary~9.4]{St16} yields the decomposition\[\ring\langle U_W\rangle\simeq\bigoplus_{e\in D}M_{n_e}(\ring\langle\Omega_e\rangle),\qquad\text{where}\quad n_e=|\D_e\cap P_W|,\]
and ensures that $\ring\langle U_W\rangle$ is semisimple if and only if $\chr(\ring)$ does not divide $|\Omega_e|$ for any $e\in D$.

By Proposition~\ref{018}, $\D_e\cap P_W=\{e'\in P_W\mid e'=ueu^{-1}\text{ for some }u\in W\}$, which is exactly the orbit of $e$ under conjugation; hence $n_e=[W:N_W(e)]$. Taking dimensions on both sides yields the cardinality of $U_W$:\[|U_W|=\dim_{_\ring}(\ring\langle U_W\rangle)=\sum_{e\in D}n_e^2\,|\Omega_e|=\sum_{e\in D}[W:N_W(e)][W:W_e].\]

\section{The algebra $HU_W$}\label{104}

Throughout this section, $\ring$ denotes a commutative ring with identity. Further, let $(W,S)$ be a Coxeter system, and let $R$ be its associated set of reflections.

For each reflection $r\in R$, we choose parameters $p_r, q_r \in \ring^\times$ such that $(p_r,q_r)=(p_{r'},q_{r'})$ whenever $r$ and $r'$ are conjugate in $W$. We set the families $\bar{p}=(p_r)_{r\in R}$ and $\bar{q}=(q_r)_{r\in R}$.

Let $HU_W(\bar{p},\bar{q})$ be the associative $\ring$-algebra presented by generators $T_s$ with $s\in S$ and $E_r$ with $r\in R$, subject to the following relations for all $s,t\in S$ and $r,r'\in R$:
\begin{gather}
\label{022}\underbrace{T_sT_tT_s\cdots}_{m_{s,t}}=\underbrace{T_tT_sT_t\cdots}_{m_{s,t}}\quad\text{for }m_{s,t}<\infty\,;\qquad T_s^2=p_sq_s^2+p_s(p_s-1)E_s\,;\\
\label{023}E_r^2=q_r^2E_r\,;\qquad E_rE_{r'}=E_{r'}E_r\,;\qquad T_sE_r=E_{srs}T_s\,;\qquad T_s E_s=p_sq_sE_s\,.
\end{gather}

Note that relations~\eqref{022} and~\eqref{023} share with Marin's algebra $\C_W(\bar{u})$~\cite[Section~3.1]{Ma17} the braid relations, the presentation of $P_W$, and the conjugation action $T_sE_r=E_{srs}T_s$. However, $HU_W(\bar{p},\bar{q})$ incorporates the absorption relation $T_sE_s=p_sq_sE_s$ and replaces the quadratic relation of $\C_W(\bar{u})$ by $T_s^2=p_sq_s^2+p_s(p_s-1)E_s$.

As a consequence of relations~\eqref{022} and~\eqref{023}, each $T_s$ is invertible in $HU_W(\bar{p},\bar{q})$, with explicit inverse given by\begin{equation}\label{024}T_s^{-1}=p_s^{-1}q_s^{-2}T_s+q_s^{-3}(p_s^{-1}-1)E_s\,.\end{equation}Accordingly, the relation $T_sE_r=E_{srs}T_s$ is equivalent to $T_sE_rT_s^{-1}=E_{srs}$. This enables a reduction in the defining relations of $HU_W(\bar{p},\bar{q})$, demonstrating that several identities suffice to be stated solely for simple generators.

For any $w\in W$, we define the element $T_w=T_{s_{i_1}}\cdots T_{s_{i_k}}\in HU_W(\bar{p},\bar{q})$, where $s_{i_1}\cdots s_{i_k}$ is a reduced expression for $w$ with each $s_{i_j}\in S$. Matsumoto's theorem~\cite{Mt64} guarantees that $T_w$ is independent of the chosen reduced expression and is therefore well-defined. By convention, $T_1=1$. Furthermore, if $u,v\in W$ satisfy $\ell(uv)=\ell(u)+\ell(v)$, then $T_{uv}=T_u T_v$. In particular, as each $T_s$ is invertible, $T_w$ is also invertible, with $T_w^{-1}=T_{s_{i_k}}^{-1}\cdots T_{s_{i_1}}^{-1}$.

\begin{pro}\label{025}
The relations $E_r^2=q_r^2E_r$ and $E_rE_{r'}=E_{r'}E_r$ are superfluous for $r,r'\in R\setminus S$. Consequently, $HU_W(\bar{p},\bar{q})$ admits a simplified presentation subject to relations~\eqref{022}, together with the following relations\begin{equation}\label{026}E_s^2=q_s^2E_s,\quad E_sE_r=E_r E_s,\quad T_sE_r=E_{srs}T_s,\quad\text{and}\quad T_sE_s=p_sq_sE_s\quad\text{for all}\quad s\in S\quad\text{and}\quad r\in R\,.\end{equation}
\end{pro}
\begin{proof}
Given $r,r'\in R\setminus S$, there exist $s,t\in S$ and $u,w\in W$ such that $r=usu^{-1}$ and $r'=wtw^{-1}$. By iteratively applying the third relation in~\eqref{026}, we obtain $E_r = T_u E_s T_u^{-1}$ and $E_{r'} = T_w E_t T_w^{-1}$. Since $q_r = q_s$, we evaluate\[E_r^2=T_uE_sT_u^{-1}T_uE_sT_u^{-1}=T_uE_s^2T_u^{-1}\refeq{026}q_s^2T_uE_sT_u^{-1}=q_r^2E_r.\]Next, by iteratively applying the third relation in~\eqref{026}, we have\[\begin{array}{rclclclclcl}
E_r E_{r'}&=&E_rT_w E_tT_w^{-1}&=&T_w(T_{w}^{-1}E_rT_w)E_tT_w^{-1}&\refeq{026}&T_w E_{w^{-1}rw} E_t T_w^{-1}\\
&&&&&\refeq{026}&T_wE_tE_{w^{-1}rw}T_w^{-1}&\refeq{026}&T_wE_tT_w^{-1}E_{r}&=&E_{r'}E_r\,.
\end{array}\]
\end{proof}

\begin{rem}\label{053}
Let $HU_W(\bar{p})$ be the associative $\ring$-algebra presented by generators $G_s$ with $s\in S$ and $F_r$ with $r\in R$, subject to the following relations for all $s,t\in S$ and $r,r'\in R$:\begin{gather}
\label{059}\underbrace{G_sG_tG_s\cdots}_{m_{s,t}}=\underbrace{G_tG_sG_t\cdots}_{m_{s,t}}\quad\text{for }m_{s,t}<\infty\,;\qquad G_s^2=p_s+p_s(p_s-1)F_s\,;\\
\label{060}F_r^2=F_r\,;\qquad F_rF_{r'}=F_{r'}F_r\,;\qquad G_sF_r=F_{srs}G_s\,;\qquad G_s F_s=p_sF_s\,.\end{gather}
Note that $HU_W(\bar{p})$ is the algebra $HU_W(\bar{p},\bar{1})$ with $\bar{1}=(1)$, and moreover it is isomorphic to $HU_W(\bar{p},\bar{q})$ by means of the assignment $G_s\mapsto q_s^{-1}T_s$ and $F_r\mapsto q_r^{-2}E_r$ for all $s\in S$ and $r\in R$.
\end{rem}

\subsection{Spanning set}\label{105}

In this subsection, we construct a spanning set for $HU_W(\bar{p},\bar{q})$ indexed by the normal forms of elements in $U_W$. To this end, we first collect several rewriting relations that allow us to move the idempotent-type generators $E_r$ to the left and reduce the length of the Coxeter group elements.

\begin{lem}\label{027}
The following relations hold in $HU_W(\bar{p},\bar{q})$.\begin{gather}
\label{030}T_wE_r=E_{wrw^{-1}}T_w\quad\text{for all}\quad w\in W\quad\text{and}\quad r\in R.
\end{gather}Consequently, any word in the generators of $HU_W(\bar{p},\bar{q})$ can be rewritten such that all generators $E_r$ appear to the left of the elements $T_s$.
\end{lem}
\begin{proof}
By definition, we have $T_sE_r=E_{srs}T_s$ for all $s\in S$. Suppose the result holds for all elements of length $k$, and let $w\in W$ with $\ell(w)=k+1$, that is, $w=su$ for some $s\in S$ and $u\in W$ such that $\ell(w)=1+\ell(u)$. Using the fact that $T_w=T_sT_u$ and the induction hypothesis, we obtain\[T_wE_r=T_sT_uE_r\refeq{030}T_sE_{uru^{-1}}T_u\refeq{023}E_{s(uru^{-1})s}T_sT_u=E_{wrw^{-1}}T_w.\]
\end{proof}

\begin{pro}\label{028}
The algebra $HU_W(\bar{p},\bar{q})$ is spanned over $\ring$ by elements of the form $E_{r_1}\cdots E_{r_k}T_w$, where $r_1,\ldots,r_k\in R$ and $w\in W$.
\end{pro}
\begin{proof}
Let $M$ be the $\ring$-submodule of $HU_W(\bar{p},\bar{q})$ spanned by all elements of the form $E_{r_1}\cdots E_{r_k}T_w$. We must show that $M=HU_W(\bar{p},\bar{q})$. Since the identity $1=T_1$ belongs to $M$, it suffices to show that $M$ is a left ideal of $HU_W(\bar{p},\bar{q})$. Let $u=E_{r_1}\cdots E_{r_k}T_w\in M$. For $r\in R$, we have $E_ru=E_rE_{r_1}\cdots E_{r_k}T_w\in M$. For $s\in S$, we apply Lemma~\ref{027} to obtain $T_su=T_sE_{r_1}\cdots E_{r_k}T_w=E_{sr_1s}\cdots E_{sr_ks}T_sT_w$. If $\ell(sw)=\ell(w)+1$, then $T_su=E_{sr_1s}\cdots E_{sr_ks}T_{sw}\in M$. If $\ell(sw)=\ell(w)-1$, then $T_w=T_sT_v$, where $w=sv$ with $v=sw$. Applying the quadratic relation, we obtain\[T_sT_w=T_s^2T_v\refeq{022}(p_sq_s^2+p_s(p_s-1)E_s)T_v=p_sq_s^2T_v+p_s(p_s-1)E_sT_v.\]Substituting this back into $T_su$, we obtain $T_su=p_sq_s^2E_{sr_1s}\cdots E_{sr_ks}T_v+p_s(p_s-1)E_{sr_1s}\cdots E_{sr_ks}E_sT_v$, which is a linear combination of elements in $M$. Therefore, $M=HU_W(\bar{p},\bar{q})$, which completes the proof.
\end{proof}

\begin{lem}\label{031}
The following relations hold in $HU_W(\bar{p},\bar{q})$.
\begin{equation}\label{032}
E_rE_{r'}=E_rE_{rr'r^{-1}}\quad\text{for all}\quad r,r'\in R.
\end{equation}
\end{lem}
\begin{proof}
First, we prove the relation when the first reflection is a simple reflection $s\in S$. From~\eqref{023}, we have $T_sE_{r'}=E_{sr's}T_s$ and $T_sE_s=p_sq_sE_s$. Since we are given $T_sE_s=p_sq_sE_s$, it follows that $E_sT_s^{-1}=(p_sq_s)^{-1}E_s$. Then\begin{equation}\label{033}
E_sE_{sr's}\refeq{023}E_sT_sE_{r'}T_s^{-1}\refeq{023}p_sq_sE_sE_{r'}T_s^{-1}\refeq{023}p_sq_sE_{r'}E_sT_s^{-1}=p_sq_sE_{r'}(p_sq_s)^{-1}E_s=E_{r'}E_s\refeq{023}E_sE_{r'}\,.\end{equation}Thus, the relation holds when $r=s\in S$. Now, if $r\in R$ is an arbitrary reflection, there exist $s\in S$ and $w\in W$ such that $r=wsw^{-1}$. By Lemma~\ref{027}, we have $E_r=T_wE_sT_w^{-1}$ and $T_wE_{w^{-1}r'w}T_w^{-1}=E_{r'}$, hence\[E_rE_{r'}\refeq{030}T_wE_sT_w^{-1}E_{r'}=T_wE_sT_w^{-1}E_{r'}T_wT_{w}^{-1}\refeq{030}T_wE_sE_{w^{-1}r'w}T_{w}^{-1}\refeq{033}T_wE_sE_{sw^{-1}r'ws}T_{w}^{-1}.\]Applying Lemma~\ref{027} again, we obtain\[E_rE_{r'}=(T_wE_sT_w^{-1})(T_wE_{sw^{-1}r'ws}T_{w}^{-1})\refeq{030}E_{wsw^{-1}}E_{wsw^{-1}r'wsw^{-1}}=E_rE_{rr'r^{-1}},\]completing the proof.
\end{proof}

For any $e\in P_W\setminus\{1\}$, we define $E_e=E_{r_1}\cdots E_{r_k}\in HU_W(\bar{p},\bar{q})$, where $b_{r_1}\cdots b_{r_k}$ is a reduced expression for $e$, so that $k=\ell(e)$. Proposition~\ref{029} and Lemma~\ref{031} guarantee that $E_e$ is independent of the chosen reduced expression and is therefore well-defined. By convention, $E_1=1$. Under this notation, Proposition~\ref{028} implies that the set $\{E_eT_w\mid e\in P_W, w\in W\}$ spans $HU_W(\bar{p},\bar{q})$ as a $\ring$-module.\medskip

The following theorem is the main result of this subsection.
\begin{thm}\label{039}
The algebra $HU_W(\bar{p},\bar{q})$ is spanned over $\ring$ by the set\begin{equation}\label{052}\{E_eT_w\mid e\in P_W\text{ and }w\text{ is the unique minimal length representative of }W_ew\}.\end{equation}Consequently, if $\ring$ is a field, then $\dim_{_{\ring}}(HU_W(\bar{p},\bar{q}))\leq|U_W|$.
\end{thm}
Before proving the theorem, we record three lemmas that describe the multiplication of idempotents and the reduction of lengths in $HU_W(\bar{p},\bar{q})$.

\begin{lem}\label{036}
The following relations hold in $HU_W(\bar{p},\bar{q})$:
\begin{equation}\label{037}
E_eE_{e'}=c_{e,e'}E_{ee'}\quad\text{for all}\quad e,e'\in P_W,
\end{equation}
where $c_{e,e'}\in\ring^\times$ is a product of $N=\ell(e)+\ell(e')-\ell(ee')$ factors of the form $q_r^2$ with $r\in R$, and $c_{e,e'}=1$ if $N=0$.
\end{lem}
\begin{proof}
If $e=1$ or $e'=1$, then $N=0$ and the relation holds trivially with $c_{e,e'}=1$ since $E_1=1$. Suppose now that $e,e'\in P_W\setminus\{1\}$, and let $b_{r_1}\cdots b_{r_k}$ and $b_{t_1}\cdots b_{t_m}$ be reduced expressions for $e$ and $e'$, respectively, so that $k=\ell(e)$ and $m=\ell(e')$. By definition, we have $E_eE_{e'}=E_{r_1}\cdots E_{r_k}E_{t_1}\cdots E_{t_m}$. By Proposition~\ref{002}, the word $b_{r_1}\cdots b_{r_k}b_{t_1}\cdots b_{t_m}$ can be transformed into a reduced expression for $ee'$ through a finite sequence of applications of the defining relations of $P_W$. Since the idempotency relation decreases the length by 1, and the other relations preserve the length, the idempotency must be applied exactly $N=k+m-\ell(ee')$ times to reach a reduced expression of length $\ell(ee')$. By Lemma~\ref{031}, we can replicate the same sequence of transformations on $E_{r_1}\cdots E_{r_k}E_{t_1}\cdots E_{t_m}$, except that each application of the idempotency on a generator associated with $r\in R$ produces a scalar factor of $q_r^2$. Therefore, $E_eE_{e'}=c_{e,e'}E_{ee'}$, where $c_{e,e'}$ is a product of $N$ terms of the form $q_r^2$.
\end{proof}

\begin{lem}\label{035}
For any $u,v\in W$, the product $T_uT_v$ can be expressed as a linear combination of elements of the form $E_eT_w$, where $e\in P_W$ and $\ell(w)\leq\ell(u)+\ell(v)$.
\end{lem}
\begin{proof}
We proceed by induction on $\ell(v)$. The base case $\ell(v)=0$ is trivial. Suppose $\ell(v)=1$, so $v=s\in S$. If $\ell(us)=\ell(u)+1$, then $T_uT_s=T_{us}$ and the claim holds. If $\ell(us)<\ell(u)$, then $u=ws$ with $\ell(w)=\ell(u)-1$, which gives $T_u=T_wT_s$. Using the quadratic relation~\eqref{022} and Lemma~\ref{027}, we obtain\[T_uT_s=T_wT_s^2\refeq{022}T_w(p_sq_s^2+p_s(p_s-1)E_s)=p_sq_s^2T_w+p_s(p_s-1)T_wE_s\refeq{030}p_sq_s^2T_w+p_s(p_s-1)E_{wsw^{-1}}T_w.\]Since $\ell(w)<\ell(u)+1=\ell(u)+\ell(v)$, the claim holds for $\ell(v)=1$. For the inductive step, suppose the result holds for elements of length $m$. For $v\in W$ with $\ell(v)=m+1$, we can write $v=sw$ for some $s\in S$ such that $\ell(w)=m$. Then $T_uT_v=(T_uT_s)T_w$. By the length $1$ case, $T_uT_s=\sum c_i E_{e_i}T_{w_i}$ with $\ell(w_i)\leq\ell(u)+1$. Further, by the induction hypothesis, each $T_{w_i}T_w=\sum d_{i,j}E_{e_{i,j}}T_{w_{i,j}}$ with $\ell(w_{i,j})\leq\ell(w_i)+\ell(w)$. Thus, by Lemma~\ref{036}, we obtain\[\textstyle T_uT_v=\sum c_i E_{e_i}T_{w_i}T_w=\sum c_iE_{e_i}(\sum d_{i,j}E_{e_{i,j}}T_{w_{i,j}})=\sum c_id_{i,j}E_{e_i}E_{e_{i,j}}T_{w_{i,j}}\refeq{037}\sum c_id_{i,j}c_{e_i,e_{i,j}}E_{e_ie_{i,j}}T_{w_{i,j}}.\]Notice that $\ell(w_{i,j})\leq\ell(w_i)+\ell(w)\leq(\ell(u)+1)+m=\ell(u)+\ell(v)$, which completes the proof.
\end{proof}

\begin{lem}\label{034}
Let $w\in W$ and $r\in R$. If $\ell(rw)<\ell(w)$, then in $HU_W(\bar{p},\bar{q})$, the element $E_rT_w$ can be expressed as a linear combination of elements of the form $E_eT_x$, where $e\in P_W$ and $x\in W$ satisfies $\ell(x)<\ell(w)$.
\end{lem}
\begin{proof}
By the strong exchange condition~\cite[Section~5.8]{Hm97}, since $\ell(rw)<\ell(w)$, there exists a reduced expression $w=s_1\cdots s_k$ and an index $i$ such that $rw=s_1\cdots\hat{s}_i\cdots s_k=uv$, where $u=s_1\cdots s_{i-1}$ and $v=s_{i+1}\cdots s_k$. This implies $w=us_iv$ and $r=us_iu^{-1}$ with $\ell(w)=\ell(u)+1+\ell(v)$, hence $T_w=T_uT_{s_i}T_v$. By Lemma~\ref{027} and the conjugation invariance $(p_r,q_r)=(p_{s_i},q_{s_i})$, we compute
\begin{equation}\label{038}
E_rT_w=E_{us_iu^{-1}}T_uT_{s_i}T_v\refeq{030}T_uE_{s_i}T_{s_i}T_v\refeq{023}p_rq_rT_uE_{s_i}T_v\refeq{030}p_rq_rE_{us_iu^{-1}}T_uT_v=p_rq_rE_rT_uT_v.\end{equation}By Lemma~\ref{035}, the product $T_uT_v$ can be expanded as a linear combination $\sum_j c_j E_{e_j}T_{x_j}$, where\[\ell(x_j)\leq\ell(u)+\ell(v)=(i-1)+(k-i)=k-1<\ell(w).\]Finally, applying Lemma~\ref{036}, we obtain\[\textstyle E_rT_w\refeq{038}p_rq_rE_r\sum_j c_j E_{e_j}T_{x_j}=\sum_j c_j p_rq_rE_rE_{e_j}T_{x_j}\refeq{037}\sum_j c_j p_rq_r c_{r,e_j}E_{re_j}T_{x_j},\]which completes the proof.
\end{proof}

\begin{proof}[Proof of Theorem~\ref{039}]
By Proposition~\ref{028}, it follows that $HU_W(\bar{p},\bar{q})$ is spanned over $\ring$ by elements of the form $E_eT_w$ for $e\in P_W$ and $w\in W$. For an idempotent $e\in P_W$, we proceed by induction on $\ell(w)$ to show that $E_eT_w$ can be expressed as a linear combination of elements $E_{e'}T_{w'}$ such that $w'$ is the unique minimal length representative of $W_{e'}w'$. If $w$ is the unique minimal length representative of the coset $W_ew$, the statement is trivially true. If $w$ is not of minimal length in $W_ew$, we have $W_ew=W_ew_0$, and then $w=uw_0$ for some $u\in W_e\setminus\{1\}$, where $w_0$ is the unique minimal length representative of $W_ew$~\cite[Corollary~3.4(ii)]{Dye90}. Consequently, there exists $r\in S_e$ such that $\ell(rw)<\ell(w)$. Since $r\in W_e$, we have $er=e$. Applying Lemma~\ref{036}, it follows that $E_eE_r=c_{e,r}E_{er}=c_{e,r}E_e$ for some scalar $c_{e,r}\in\ring^\times$. Then, $E_e=c_{e,r}^{-1}E_eE_r$. Since $\ell(rw)<\ell(w)$, Lemma~\ref{034} guarantees that $E_rT_w$ can be expanded as a linear combination $\sum_i c_iE_{e_i}T_{w_i}$ for some $e_i\in P_W$ and $w_i\in W$ satisfying $\ell(w_i)<\ell(w)$. Thus,\begin{equation}\label{065}\textstyle E_eT_w=c_{e,r}^{-1}E_eE_rT_w=c_{e,r}^{-1}E_e\sum_i c_iE_{e_i}T_{w_i}=\sum_i c_{e,r}^{-1}c_iE_eE_{e_i}T_{w_i}\refeq{037}\sum_i c_{e,r}^{-1}c_ic_{e,e_i}E_{ee_i}T_{w_i}.\end{equation}By the induction hypothesis, each of the terms $E_{ee_i}T_{w_i}$ can be further expressed as a linear combination of minimal length representatives for their respective cosets $W_{ee_i}w_i$. This completes the induction and the proof.
\end{proof}

\subsection{Free basis}\label{106}

We now establish that the spanning set described in Theorem~\ref{039} is a free basis for $HU_W(\bar{p},\bar{q})$. Specifically, the goal of this subsection is to prove the following theorem.
\begin{thm}\label{054}
The $\ring$-algebra $HU_W(\bar{p},\bar{q})$ is a free $\ring$-module of rank $|U_W|$ with basis $\B$ given in~\eqref{052}.
\end{thm}

To prove Theorem~\ref{054}, we embed $\ring$ into an auxiliary commutative $\ring$-algebra $\bK$ containing square roots of the parameters $p_r$, and construct a $\ring$-algebra homomorphism from $HU_W(\bar{p})$ into the monoid algebra $\bK\langle U_W\rangle$. We then establish the linear independence of $\B$ by a triangularity argument with respect to the partial order $\preceq$ on $P_W$.\medskip

Let $C$ be the set of $W$-conjugacy classes in $R$, and consider the monoid $M_C$ presented by generators $x_c$ with $c\in C$, subject to the relations\[x_c^2=1\quad\text{and}\quad x_cx_{c'}=x_{c'}x_c\quad\text{for all}\quad c,c'\in C.\]From these defining relations, every element of $M_C$ is uniquely represented by a finite subset $E\subseteq C$; specifically, we write $u_E=x_{c_1}\cdots x_{c_k}$ whenever $E=\{c_1,\ldots,c_k\}$ with $|E|=k$, and hence $u_Eu_{E'}=u_{E\triangle E'}$.

Since $p_r=p_{r'}$ for all reflections $r,r'$ in the same $W$-conjugacy class $c$, we set $p_c=p_r$. Let $\bK$ be the $\ring$-algebra on the free $\ring$-module $\ring\langle M_C\rangle$ with multiplication defined on the basis for all finite subsets $E,E'\subseteq C$ by\[u_Eu_{E'}=p_{c_1}\cdots p_{c_k}\,u_{E\triangle E'}\quad\text{where}\quad E\cap E'=\{c_1,\ldots,c_k\}\quad\text{with}\quad|E\cap E'|=k.\]This product is associative because for any finite subsets $E,E',E''\subseteq C$, the coefficient of $u_{E\triangle E'\triangle E''}$ in both $(u_Eu_{E'})u_{E''}$ and $u_E(u_{E'}u_{E''})$ is the product of $p_c$ over all $c\in(E\cap E')\cup(E\cap E'')\cup(E'\cap E'')$. Note that $\bK$ is a twisted monoid algebra in the sense of~\cite{Wi07}. Since $\bK$ is a free $\ring$-module with basis $M_C$ containing $u_\emptyset=1$, the canonical map $\ring\to\bK$ is injective, and each $x_c=u_{\{c\}}$ is invertible in $\bK$ with $x_c^2=p_c$ and inverse $x_c^{-1}=p_c^{-1}x_c$.

For each $r\in R$, let $x_r:=x_c$, where $c\in C$ denotes the $W$-conjugacy class of $r$. In the monoid algebra $\bK\langle U_W\rangle$, we define $\bg_s=x_ss+x_s(x_s-1)b_s$ for each $s\in S$, and $\bb_r=b_r$ for each $r\in R$.
\begin{lem}\label{061}
For any expression $w=s_1\cdots s_m$ in $W$ with $s_1,\ldots,s_m\in S$, we have\begin{equation}\label{062}\bg_{s_1}\cdots\bg_{s_m}=\Bigg(\,\prod_{i=1}^m(x_{r_i}+x_{r_i}(x_{r_i}-1)b_{r_i})\Bigg)w\,,\quad\text{where}\quad r_i=s_1\cdots s_{i-1}s_is_{i-1}\cdots s_1\quad\text{for each}\quad i\in[m].\end{equation}
\end{lem}
\begin{proof}
We proceed by induction on $m\geq0$. For $m=0$, $w=1$ and both sides equal $1$. For $m=1$, we have $r_1=s_1$ and $\bg_{s_1}=x_{s_1}s_1+x_{s_1}(x_{s_1}-1)b_{s_1}=(x_{s_1}+x_{s_1}(x_{s_1}-1)b_{s_1})s_1$ by~\eqref{001}. Suppose the formula holds for $u=s_1\cdots s_{m-1}$ with $m\ge 2$. Since $u\in W$ and $sb_r=b_{srs}s$ for all $s\in S$ and $r\in R$ by~\eqref{001}, an immediate induction on word length gives $ub_{s_m}=b_{us_mu^{-1}}u=b_{r_m}u$, where $r_m=us_mu^{-1}$. Moreover, since $r_m$ is conjugate to $s_m$ in $W$, we have $x_{r_m}=x_{s_m}$. Using the induction hypothesis and the centrality of $x_{r_m}\in\bK$, we compute\[\begin{array}{rcl}
\bg_{s_1}\cdots\bg_{s_{m-1}}\bg_{s_m}&=&\big(\prod_{i=1}^{m-1}(x_{r_i}+x_{r_i}(x_{r_i}-1)b_{r_i})\big)u\,(x_{s_m}+x_{s_m}(x_{s_m}-1)b_{s_m})s_m\\[0.25cm]
&=&\big(\prod_{i=1}^{m-1}(x_{r_i}+x_{r_i}(x_{r_i}-1)b_{r_i})\big)(x_{r_m}u+x_{r_m}(x_{r_m}-1)ub_{s_m})s_m\\[0.25cm]
&=&\big(\prod_{i=1}^{m-1}(x_{r_i}+x_{r_i}(x_{r_i}-1)b_{r_i})\big)(x_{r_m}+x_{r_m}(x_{r_m}-1)b_{r_m})us_m\\[0.25cm]
&=&\big(\prod_{i=1}^m(x_{r_i}+x_{r_i}(x_{r_i}-1)b_{r_i})\big)w,\end{array}\]
completing the induction.
\end{proof}

\begin{lem}\label{063}
The elements $\bg_s$ and $\bb_r$ satisfy the defining relations of $HU_W(\bar{p})$ in~\eqref{059} and~\eqref{060}. Consequently, there is a $\ring$-algebra homomorphism $\Psi:HU_W(\bar{p})\to\bK\langle U_W\rangle$ sending $G_s\mapsto\bg_s$ and $F_r\mapsto\bb_r$.
\end{lem}
\begin{proof}
By~\cite[Corollary~1.4.4]{BjBr05}, if $w=s_1\cdots s_m$ is a reduced expression in $W$, the reflections $r_1,\ldots,r_m$ in Lemma~\ref{061} are pairwise distinct and form precisely the set $N^{_S}(w)=\{r\in R\mid \ell(rw)<\ell(w)\}$ in~\eqref{041}. Since the generators $b_r$ commute in $P_W$, the right-hand side of~\eqref{062} equals\begin{equation}\label{055}\Bigg(\,\prod_{r\in N^{_S}(w)}x_r(1+(x_r-1)b_r)\Bigg)w,\end{equation}which depends only on $w$ and not on the chosen reduced expression. Applying this to the two reduced expressions of $\omega_{s,t}$ for $m_{s,t}<\infty$ gives the braid relation $\bg_s\bg_t\bg_s\cdots=\bg_t\bg_s\bg_t\cdots$. For the quadratic relation in~\eqref{059}, we compute\[\begin{array}{rclcl}
\bg_s^2&=&x_s^2s^2+x_s^2(x_s-1)(sb_s+b_ss)+x_s^2(x_s-1)^2b_s^2
&\refeq{001}&x_s^2+x_s^2(x_s-1)(x_s+1)b_s\\[0.1cm]
&&&=&x_s^2+x_s^2(x_s^2-1)b_s\,\,\,=\,\,\,p_s+p_s(p_s-1)\bb_s.
\end{array}\]The relations $\bb_r^2=\bb_r$ and $\bb_r\bb_{r'}=\bb_{r'}\bb_r$ hold directly by~\eqref{001}. For the remaining relations in~\eqref{060}, from~\eqref{001} and~\eqref{004}, we obtain
\begin{gather*}
\bg_s\bb_r\refeq{001}x_sb_{srs}s+x_s(x_s-1)b_sb_r\refeq{004}x_sb_{srs}s+x_s(x_s-1)b_sb_{srs}\refeq{001}b_{srs}\big(x_ss+x_s(x_s-1)b_s\big)=\bb_{srs}\bg_s\,;\\
\bg_s\bb_s=(x_ss+x_s(x_s-1)b_s)b_s\refeq{001}x_sb_s+x_s(x_s-1)b_s=x_s^2b_s=p_s\bb_s,
\end{gather*}concluding the proof.
\end{proof}

We are now in a position to prove Theorem~\ref{054}.
\begin{proof}[Proof of Theorem~\ref{054}]
By Theorem~\ref{039}, the set $\B$ spans $HU_W(\bar{p},\bar{q})$ over $\ring$. Under the isomorphism between $HU_W(\bar{p},\bar{q})$ and $HU_W(\bar{p})$ of Remark~\ref{053}, each element $E_eT_w\in\B$ corresponds to a $\ring^\times$-multiple of $F_eG_w\in HU_W(\bar{p})$, where $F_e=F_{r_1}\cdots F_{r_k}$ for any reduced expression $e=b_{r_1}\cdots b_{r_k}$ and $G_w=G_{s_1}\cdots G_{s_m}$ for any reduced expression $w=s_1\cdots s_m$. Thus, it suffices to prove that $\B'=\{F_eG_w\mid E_eT_w\in\B\}$ is $\ring$-linearly independent in $HU_W(\bar{p})$.\medskip

For every $F_eG_w\in\B'$, where $e=b_{r_1}\cdots b_{r_k}$ and $w=s_1\cdots s_m$ are reduced expressions, equation~\eqref{055} gives\[\begin{array}{rclcl}
\Psi(F_eG_w)&=&\bb_{r_1}\cdots\bb_{r_k}\,\bg_{s_1}\cdots\bg_{s_m}&\refeq{055}&e\big(\,\prod_{r\in N^{_S}(w)}(x_r+x_r(x_r-1)b_r)\big)w\\[0.15cm]
&&&=&\big(\,\prod_{r\in N^{_S}(w)}x_r\big)e\big(\,\prod_{r\in N^{_S}(w)}(1+(x_r-1)b_r)\big)w\\[0.15cm]
&&&=&\big(\,\prod_{r\in N^{_S}(w)}x_r\big)e\big(1+\sum_{\emptyset\neq J\subseteq N^{_S}(w)}\prod_{r\in J}(x_r-1)b_r\big)w\\[0.15cm]
&&&=&\big(\,\prod_{r\in N^{_S}(w)}x_r\big)\big(ew+\sum_{\emptyset\neq J\subseteq N^{_S}(w)}(\prod_{r\in J}(x_r-1))(e\prod_{r\in J}b_r)w\big).
\end{array}\]Since $w$ is the minimal length representative of $W_ew$, Lemma~\ref{042}\eqref{043} with $W'=W_e$ yields $N^{_S}(w)\cap W_e=N^{_S}(1)\cap W_e=\emptyset$. Moreover, for every non-empty subset $J\subseteq N^{_S}(w)$, the idempotent $e'=e\prod_{r\in J}b_r$ satisfies $e'\preceq e$, and in fact $e'\neq e$, otherwise $eb_r=e$ for any $r\in J$, implying $r\in R_e\subseteq W_e$ by Lemma~\ref{013}, contradicting the fact that $N^{_S}(w)\cap W_e=\emptyset$.

Suppose now that $\sum_{(e,w)\in I}a_{e,w}F_eG_w = 0$ in $HU_W(\bar{p})$ for some finite non-empty set $I$ of pairs with $E_eT_w\in\B$ and non-zero coefficients $a_{e,w}\in\ring$. Choose $(e_0,w_0)\in I$ such that $e_0$ is maximal with respect to $\preceq$ among $\{e\mid(e,w)\in I\}$. Applying $\Psi$, every term in $\Psi(F_eG_w)$ has left idempotent either $e$ or some $e'\preceq e$ with $e'\neq e$, so by maximality of $e_0$, Proposition~\ref{008}\eqref{009}, and Proposition~\ref{014}, the basis element $e_0w_0\in U_W$ appears in $\Psi(F_eG_w)$ if and only if $(e,w)=(e_0,w_0)$ (specifically, only in the first term of $\Psi(F_{e_0}G_{w_0})$), with coefficient $\prod_{r\in N^{_S}(w_0)}x_r$. Extracting the coefficient of $e_0w_0$ in $\Psi(\sum_{(e,w)\in I}a_{e,w}F_eG_w)=0$ gives $a_{e_0,w_0}\prod_{r\in N^{_S}(w_0)}x_r=0$ in $\bK$ because $U_W$ is a $\bK$-basis of $\bK\langle U_W\rangle$. Moreover, since each $x_r$ is invertible in $\bK$ and $\ring\hookrightarrow\bK$ is injective, this forces $a_{e_0,w_0}=0$, which is a contradiction. Therefore, $\B'$ is a $\ring$-basis of $HU_W(\bar{p})$, and hence $\B$ is a $\ring$-basis of $HU_W(\bar{p},\bar{q})$.
\end{proof}

As a direct consequence of the preceding construction, we obtain an explicit isomorphism between $HU_W(\bar{p},\bar{q})$ and the monoid algebra $\ring\langle U_W\rangle$ whenever the parameters admit square roots in $\ring$.
\begin{crl}\label{056}
Suppose there exists a family $(x_r\mid r\in R)$ in $\ring^\times$, constant on $W$-conjugacy classes, such that $x_r^2=p_r$ for all $r\in R$. Then $HU_W(\bar{p},\bar{q})\simeq\ring\langle U_W\rangle$ as $\ring$-algebras, via the isomorphism sending\[T_s\mapsto q_sx_ss+q_sx_s(x_s-1)b_s\qquad\text{and}\qquad E_r\mapsto q_r^2b_r.\]
In particular, if $W$ is finite and $\ring$ is an algebraically closed field whose characteristic does not divide $|\Omega_e|$ for any $e\in D$, then $HU_W(\bar{p},\bar{q})$ is semisimple with Artin--Wedderburn decomposition\[HU_W(\bar{p},\bar{q})\simeq \bigoplus_{e\in D} M_{n_e}(\ring\langle\Omega_e\rangle),\qquad\text{where}\quad n_e=[W:N_W(e)],\]where $D\subseteq P_W$ is a transversal containing exactly one idempotent from each $\D$-class of $U_W$.
\end{crl}
\begin{proof}
By Remark~\ref{053}, it suffices to show that $HU_W(\bar{p})\simeq\ring\langle U_W\rangle$. By the exact same computations as in Lemmas~\ref{061} and~\ref{063}, using the central invertible elements $x_r\in\ring^\times$ in place of those in $\bK$, the assignment $G_s\mapsto x_ss+x_s(x_s-1)b_s$ and $F_r\mapsto b_r$ defines a $\ring$-algebra homomorphism $\Psi:HU_W(\bar{p})\to\ring\langle U_W\rangle$. The triangularity argument in the proof of Theorem~\ref{054} shows that $\Psi$ maps the $\ring$-basis $\B'$ of $HU_W(\bar{p})$ to a $\ring$-linearly independent subset of $\ring\langle U_W\rangle$, so $\Psi$ is injective. Moreover, $\Psi(F_r)=b_r$ and $\Psi\big(x_s^{-1}G_s-(x_s-1)F_s\big)=s$ for all $r\in R$ and $s\in S$, so $\Psi$ is surjective. Composing with the isomorphism of Remark~\ref{053} gives the stated isomorphism. The final assertion follows immediately from Subsection~\ref{057}.
\end{proof}

\begin{rem}\label{112}
Under the hypotheses of Corollary~\ref{056} together with Lemma~\ref{031}, rewriting the presentation~\eqref{059}--\eqref{060} of $HU_W(\bar{p})$ in terms of $H_s:=x_s^{-1}G_s$ for all $s\in S$, we get the relations\begin{gather*}
\underbrace{H_sH_tH_s\cdots}_{m_{s,t}}=\underbrace{H_tH_sH_t\cdots}_{m_{s,t}}\quad\text{for}\quad m_{s,t}<\infty\,;\\
F_r^2=F_r\,;\qquad F_rF_{r'}=F_{r'}F_r\,;\qquad F_rF_{r'}=F_rF_{rr'r}\,;\\
H_sF_r=F_{srs}H_s\,;\qquad H_sF_s=x_sF_s\,;\\
H_s^2=1+(x_s-1)F_s(1+H_s)\,.
\end{gather*}This shows that $HU_W(\bar{p})$ is the quotient of Marin's extended Iwahori--Hecke algebra $C_W(\bar{x})$~\cite[Subsection~3.1]{Ma17}, where $\bar{x}=(x_r)$, by the relations $H_sF_s=x_sF_s$ for all $s\in S$.
\end{rem}

\subsection{Specialization, quotients, and semisimplicity}\label{107}

In this subsection, we record the specialization of $HU_W(\bar{p},\bar{q})$ to the monoid algebra of $U_W$, establish its semisimplicity over arbitrary fields of admissible characteristic, and describe its natural quotient onto the group algebra of $W$.\medskip

Let $\SS$ be the ring of Laurent polynomials generated over $\ZZ$ by the invertible families $\bar{p}$ and $\bar{q}$, let $H_\SS$ be the algebra $HU_W(\bar{p},\bar{q})$ over this ring, and let $\phi:\SS\to\ZZ$ be the ring homomorphism satisfying $\phi(p_r)=\phi(q_r)=1$ for all $r\in R$. In particular, we can consider $\ZZ$ as an $\SS$-module, with action given by $s\cdot a=\phi(s)a$ for all $s\in\SS$ and $a\in\ZZ$.
\begin{pro}\label{113}
The algebra $H_\SS\otimes_\SS\ZZ$ is isomorphic to the monoid algebra $\ZZ\langle U_W\rangle$.
\end{pro}
\begin{proof}
Under the specialization $\phi$, the defining relations~\eqref{022} and~\eqref{023} in $H_\SS\otimes_\SS\ZZ$ become:\begin{gather*}
\underbrace{(T_s\otimes1)(T_t\otimes1)(T_s\otimes1)\cdots}_{m_{s,t}}=(T_sT_tT_s\cdots)\otimes1\refeq{022}(T_tT_sT_t\cdots)\otimes1=\underbrace{(T_t\otimes1)(T_s\otimes1)(T_t\otimes1)\cdots}_{m_{s,t}}\quad\text{for}\quad m_{s,t}<\infty\,;\\
(T_s\otimes1)^2=T_s^2\otimes1\refeq{022}(p_sq_s^2+p_s(p_s-1)E_s)\otimes1=1\otimes p_sq_s^2\cdot1+E_s\otimes p_s(p_s-1)\cdot1=1\otimes1\,;\\
(E_r\otimes1)^2=E_r^2\otimes1\refeq{023}q_r^2E_r\otimes1=E_r\otimes q_r^2\cdot1=E_r\otimes1\,;\\
(E_r\otimes1)(E_{r'}\otimes1)=E_rE_{r'}\otimes1\refeq{023}E_{r'}E_r\otimes1=(E_{r'}\otimes1)(E_r\otimes1)\,;\\
(T_s\otimes1)(E_r\otimes1)=T_sE_r\otimes1\refeq{023}E_{srs}T_s\otimes1=(E_{srs}\otimes1)(T_s\otimes1)\,;\\
(T_s\otimes1)(E_s\otimes1)=T_sE_s\otimes1\refeq{023}p_sq_sE_s\otimes1=E_s\otimes p_sq_s\cdot1=E_s\otimes1\,.\end{gather*}These facts together with~\eqref{000} and~\eqref{001} imply the existence of a surjective algebra homomorphism $\varphi:\ZZ\langle U_W\rangle\to H_\SS\otimes_\SS\ZZ$ satisfying $\varphi(s)=T_s\otimes1$ and $\varphi(b_r)=E_r\otimes1$ for all $s\in S$ and $r\in R$.

Now, we regard $\ZZ\langle U_W\rangle$ as an $\SS$-algebra via the action given by $c\cdot g=\phi(c)g$ for all $c\in\SS$ and $g\in\ZZ\langle U_W\rangle$. Consequently, by~\eqref{000} and~\eqref{001}, the following relations hold in $\ZZ\langle U_W\rangle$:\begin{gather*}
s^2\refeq{000}1=p_sq_s^2\cdot1+p_s(p_s-1)\cdot b_s\quad\text{and}\quad(st)^{m_{s,t}}\refeq{000}1\quad\text{for}\quad m_{s,t}<\infty\,;\\
b_r^2\refeq{001}b_r=q_r^2\cdot b_r\,;\qquad b_rb_{r'}\refeq{001}b_{r'}b_r\,;\qquad sb_r\refeq{001}b_{srs}s\,;\qquad sb_s\refeq{001}b_s=p_sq_s\cdot b_s\,.\end{gather*}These facts together with~\eqref{022} and~\eqref{023} imply the existence of a surjective $\SS$-algebra homomorphism $\psi':H_\SS\to\ZZ\langle U_W\rangle$ satisfying $\psi'(T_s)=s$ and $\psi'(E_r)=b_r$ for all $s\in S$ and $r\in R$.

Consider the $\ZZ$-bilinear map $f:H_\SS\times\ZZ\to\ZZ\langle U_W\rangle$ defined by $f(h,a)=a\cdot\psi'(h)$. This map is $\SS$-balanced, indeed, for any $c\in \SS$, $h\in H_\SS$, and $a\in\ZZ$, using that $\psi'$ is an $\SS$-algebra homomorphism and the $\SS$-action on $\ZZ\langle U_W\rangle$, we have\[f(c\cdot h,a)=a\cdot\psi'(c\cdot h)=a\cdot(c\cdot\psi'(h))=a\phi(c)\psi'(h)=(\phi(c)a)\cdot\psi'(h)=f(h,\phi(c)a)=f(h,c\cdot a).\]By the universal property of the tensor product $H_\SS \otimes_\SS \ZZ$, there exists a unique homomorphism of $\ZZ$-modules $\psi:H_\SS\otimes_\SS\ZZ\to\ZZ\langle U_W\rangle$ satisfying $\psi(h\otimes a)=a\cdot\psi'(h)$ for all $h\in H_\SS$ and $a\in \ZZ$. In particular,\[\psi(T_s\otimes1)=\psi'(T_s)=s\quad\text{and}\quad\psi(E_r\otimes1)=\psi'(E_r)=b_r\quad\text{for all}\quad s\in S\quad\text{and}\quad r\in R.\]Furthermore, since $\psi'$ preserves the multiplicative structure of $H_\SS$, for any $h_1\otimes a_1,h_2\otimes a_2\in H_\SS\otimes_\SS\ZZ$, we compute:\[\psi\big((h_1\otimes a_1)(h_2\otimes a_2)\big)=\psi(h_1h_2\otimes a_1a_2)=(a_1a_2)\cdot\psi'(h_1h_2)=(a_1\cdot\psi'(h_1))(a_2\cdot\psi'(h_2))=\psi(h_1\otimes a_1)\psi(h_2\otimes a_2)\]and $\psi(1 \otimes 1) = \psi'(1) = 1$. Thus, $\psi$ is a homomorphism of $\ZZ$-algebras. Finally, evaluating the compositions on the generators of each algebra, we obtain $(\psi\circ\varphi)(s)=\psi(T_s\otimes 1)=s$, $(\psi\circ\varphi)(b_r)=\psi(E_r\otimes1)=b_r$, $(\varphi\circ\psi)(T_s\otimes 1)=\varphi(s)=T_s\otimes1$, and $(\varphi\circ\psi)(E_r\otimes1)=\varphi(b_r)=E_r\otimes1$. Therefore, $\varphi$ is an isomorphism of $\ZZ$-algebras.
\end{proof}
Together with Theorem~\ref{054}, the proposition above shows that the $\SS$-algebra $H_\SS$ is a free $\SS$-module whose specialization $H_\SS\otimes_\SS\ZZ$ at $p_r=q_r=1$ for all $r\in R$ recovers $\ZZ\langle U_W\rangle$. Moreover, combining Corollary~\ref{056} with the results of Subsection~\ref{057} yields the semisimplicity of $HU_W(\bar{p},\bar{q})$ without requiring square roots of the parameters in $\ring$.

\begin{pro}\label{058}
Suppose that $W$ is finite, and let $\ring$ be a field with algebraic closure $\bar{\ring}$. The scalar extension $HU_W(\bar{p},\bar{q})\otimes_\ring\bar{\ring}$ is semisimple if and only if $\chr(\ring)$ does not divide $|\Omega_e|$ for any $e\in D$. In particular:
\begin{enumerate}
\item\label{068}If $\chr(\ring)\nmid|\Omega_e|$ for all $e\in D$, then $HU_W(\bar{p},\bar{q})$ is semisimple.
\item\label{069}Conversely, if $HU_W(\bar{p},\bar{q})$ is semisimple and either $\ring$ is a perfect field or there exists a conjugation-invariant family $(x_r\mid r\in R)$ in $\ring^\times$ with $x_r^2=p_r$, then $\chr(\ring)\nmid|\Omega_e|$ for all $e\in D$.
\end{enumerate}
\end{pro}
\begin{proof}
Since $\bar{\ring}$ contains square roots of all $p_r\in\ring^\times$ and has the same characteristic as $\ring$, Corollary~\ref{056} gives $HU_W(\bar{p},\bar{q})\otimes_\ring\bar{\ring}\simeq\bar{\ring}\langle U_W\rangle$. By Subsection~\ref{057}, $\bar{\ring}\langle U_W\rangle$ is semisimple if and only if $\chr(\ring)\nmid|\Omega_e|$ for all $e\in D$, which proves the first assertion.

For~\eqref{068}, if $HU_W(\bar{p},\bar{q})\otimes_\ring\bar{\ring}$ is semisimple, let $J$ denote the Jacobson radical of the finite-dimensional $\ring$-algebra $HU_W(\bar{p},\bar{q})$~\cite[Subsection~4.3]{ErdHol18}. Since $J$ is a nilpotent two-sided ideal of $HU_W(\bar{p},\bar{q})$, the extension $J\otimes_\ring\bar{\ring}$ is a nilpotent two-sided ideal of the semisimple algebra $HU_W(\bar{p},\bar{q})\otimes_\ring\bar{\ring}$, whence $J\otimes_\ring\bar{\ring}=0$~\cite[Theorem~4.23(g) and Exercise~4.6]{ErdHol18}. This forces $J=0$, so $HU_W(\bar{p},\bar{q})$ is semisimple~\cite[Theorem~4.23(g)]{ErdHol18}.

For~\eqref{069}, if conjugation-invariant square roots $x_r\in\ring^\times$ exist, then $HU_W(\bar{p},\bar{q})\simeq\ring\langle U_W\rangle$ by Corollary~\ref{056}, and the claim follows directly from Subsection~\ref{057}. If $\ring$ is perfect and $HU_W(\bar{p},\bar{q})$ is semisimple, then its Jacobson radical is $J=0$ by~\cite[Theorem~4.23(g)]{ErdHol18}, and $\bar{\ring}$ is a separable algebraic extension of $\ring$. Hence the Jacobson radical of $HU_W(\bar{p},\bar{q})\otimes_\ring\bar{\ring}$ is $J\otimes_\ring\bar{\ring}=0$ by~\cite[Theorem~5.17]{Lam01}; thus $HU_W(\bar{p},\bar{q})\otimes_\ring\bar{\ring}$ is semisimple~\cite[Theorem~4.23(g)]{ErdHol18}, and $\chr(\ring)\nmid|\Omega_e|$ for all $e\in D$ by the first assertion.
\end{proof}

\begin{rem}\label{114}
The hypothesis on the existence of square roots in Corollary~\ref{056} cannot be omitted in general. For instance, in type $\Arm_1$, where $W=\{1,s\}$ and $U_W=\{1,s,b_s\}$, consider the function field $\ring=\CC(p)$. Since $F_s$ is a central idempotent with $F_sG_s=pF_s$, the algebra decomposes as $HU_W(p)=F_s HU_W(p)\oplus(1-F_s)HU_W(p)$. The first factor is isomorphic to $\ring$ because $F_sHU_W(p)=\ring F_s$, while in the second factor the element $y=(1-F_s)G_s$ satisfies $y^2=(1-F_s)(p+p(p-1)F_s)=p(1-F_s)$, giving $(1-F_s)HU_W(p)\simeq\ring[y]/(y^2-p)\simeq\CC(\sqrt{p})$. Thus $HU_W(p)\simeq\ring\oplus\CC(\sqrt{p})$, which is semisimple by Proposition~\ref{058}. On the other hand, setting $p=1$, the same decomposition in $\ring\langle U_W\rangle$ yields $(1-b_s)\ring\langle U_W\rangle\simeq\ring[y]/(y^2-1)\simeq\ring\oplus\ring$, so $\ring\langle U_W\rangle\simeq\ring\oplus\ring\oplus\ring$. Consequently, the algebras $HU_W(p)$ and $\CC(p)\langle U_W\rangle$ are not isomorphic. Moreover, over the imperfect field $\ring=\FF_2(p)$ of characteristic $2$, the same computation yields $HU_W(p)\simeq\FF_2(p)\oplus\FF_2(\sqrt{p})$, which is semisimple even though $\chr(\ring)=2$ divides $|\Omega_1|=|W|=2$. Thus, the hypotheses in Proposition~\ref{058}\eqref{069} cannot be omitted in general.
\end{rem}

Finally, we describe the quotient of $HU_W(\bar{p},\bar{q})$ obtained by annihilating the generators $E_r$, which mirrors the projection from $U_W$ onto $W$ modulo $P_W\setminus\{1\}$.
\begin{pro}\label{064}
Let $I$ be the two-sided ideal of $HU_W(\bar{p},\bar{q})$ generated by $\{E_r\mid r\in R\}$. Then $I$ is the free $\ring$-submodule with basis $\{E_eT_w\in\B\mid e\neq1\}$, and the quotient algebra $HU_W(\bar{p},\bar{q})/I$ is a free $\ring$-module with basis $\{T_w+I\mid w\in W\}$, presented by generators $\bar{T}_s$ subject to the braid relations and $\bar{T}_s^2=p_sq_s^2$.
\end{pro}
\begin{proof}
Let $M$ be the $\ring$-submodule of $HU_W(\bar{p},\bar{q})$ spanned by $\{E_eT_w\mid e\in P_W\setminus\{1\}\text{ and }w\in W\}$. Clearly $E_r=E_{b_r}T_1\in M$ for all $r\in R$, and $M\subseteq I$ since $E_e$ is a nonempty product of generators $E_r$ whenever $e\neq 1$. Moreover, $M$ is a two-sided ideal of $HU_W(\bar{p},\bar{q})$; indeed, for any $e\in P_W\setminus\{1\}$, $w\in W$, $r\in R$, and $s\in S$, Lemma~\ref{027}, Lemma~\ref{036}, and Lemma~\ref{035} show that $E_r(E_eT_w)$, $(E_eT_w)E_r$, $T_s(E_eT_w)$, and $(E_eT_w)T_s$ are linear combinations of elements of the form $E_{e'}T_{w'}$ where $e'$ is a product in $P_W$ involving $e$ or $ses$. Since $e\neq 1$ and $1$ is the maximum of $(P_W,\preceq)$, we have $e'\neq1$ in every case, otherwise $1\preceq e\preceq1$ or $1\preceq ses\preceq1$, forcing $e=1$, a contradiction. Since $M$ is a two-sided ideal containing $\{E_r\mid r\in R\}$, it follows that $I\subseteq M$, and thus $M=I$. Furthermore, the reduction procedure in~\eqref{065} of the proof of Theorem~\ref{039} expresses every $E_eT_w$ with $e\neq1$ as a linear combination of elements $E_{e'}T_{w'}\in\B$ with $e'\preceq e$, and hence $e'\neq 1$. Therefore $I$ is spanned by $\{E_eT_w\in\B\mid e\neq 1\}$. Since $\B=\{T_w\mid w\in W\}\sqcup\{E_eT_w\in\B\mid e\neq1\}$ is a free $\ring$-basis of $HU_W(\bar{p},\bar{q})$ by Theorem~\ref{054}, it follows that $I$ is free with basis $\{E_eT_w\in\B\mid e\neq1\}$, and so $HU_W(\bar{p},\bar{q})/I$ is free with basis $\{T_w+I\mid w\in W\}$. Setting $E_r=0$ in~\eqref{022} and~\eqref{023} yields the stated presentation of $HU_W(\bar{p},\bar{q})/I$.
\end{proof}

\begin{crl}\label{066}
If there exists a conjugation-invariant family $(x_r\mid r\in R)$ in $\ring^\times$ such that $x_r^2=p_r$ for all $r\in R$, then\[HU_W(\bar{p},\bar{q})/I\simeq\ring\langle W\rangle\,,\quad\text{where}\quad I=(E_r\mid r\in R).\]
\end{crl}
\begin{proof}
By Proposition~\ref{064}, the quotient $HU_W(\bar{p},\bar{q})/I$ is generated by $\bar{T}_s$ with $s\in S$ subject to the braid relations and $\bar{T}_s^2=p_sq_s^2$. By conjugation invariance of $(x_r)$ and $(q_r)$, the assignment $\bar{T}_s\mapsto x_sq_s s$ preserves the braid relations, since $m_{s,t}$ odd implies that $s$ and $t$ are conjugate in $W$, so $x_sq_s=x_tq_t$, and maps $\bar{T}_s^2$ to $x_s^2q_s^2s^2=p_sq_s^2$. Similarly, $s\mapsto (x_sq_s)^{-1}\bar{T}_s$ respects the defining relations of $\ring\langle W\rangle$, yielding mutually inverse $\ring$-algebra homomorphisms.
\end{proof}

\section{Classical and dihedral types}\label{108}

In this section, we give an explicit combinatorial description of the idempotent semilattice $P_W$, the $\D$-classes, and the maximal subgroups $\Omega_e\simeq\H_e$ of $U_W$ for the remaining infinite families of finite Coxeter groups. In type $\Arm_{n-1}$ with $W=\sym_n$, these invariants were determined in~\cite{OrSaSchZa22} (see also Remarks~\ref{049} and~\ref{051}): $P_{\sym_n}$ is isomorphic to the lattice of set partitions of $[n]$, two idempotents are $\D$-equivalent if and only if they have the same block-size multiplicities~\cite[Proposition~3.5]{OrSaSchZa22}, and the maximal subgroups are direct products $\sym_{m_1}\times\cdots\times\sym_{m_k}$~\cite[Corollary~3.3]{OrSaSchZa22}. In particular, if $\chr(\ring)\nmid n!$, then $\ring\langle U_{\sym_n}\rangle$ is split semisimple by Subsection~\ref{057}, \cite[Corollary~4.4.9]{JaKe85}, and~\cite[Theorem~10.33]{CuRe81}, and by Corollary~\ref{056} the same holds for $HU_{\sym_n}(\bar{p},\bar{q})$ whenever $p_r$ admits a square root in $\ring^\times$. Moreover, as in~\cite[Theorem~3.11]{PreArJu26}, $\ring\langle U_{\sym_n}\rangle$ is cellular over any commutative ring $\ring$ with unit by~\cite[Corollary~6]{Wi07}, \cite[Example~(1.2)]{GrLe96}, and~\cite[Subsection~3.2]{GeGo13} (cf.~Corollary~\ref{074}), and hence so is $HU_{\sym_n}(\bar{p},\bar{q})$ whenever $p_r$ admits a square root in $\ring^\times$ by Corollary~\ref{056}.

\subsection{Type $\Brm_n$}\label{109}

Let $(W,S)$ be the Coxeter system of type $\Brm_n$ for $n\geq1$. As usual, we identify $W$ with the hyperoctahedral group $\sym_n^\Brm$ of signed permutations of $[\pm n]:=-[n]\cup[n]$ of order $2^nn!$, that is, bijections $w$ of $[\pm n]$ satisfying $w(-a)=-w(a)$ for all $a\in[\pm n]$~\cite[Subsection~8.1]{BjBr05}. The set of reflections $R$ of $W$, of cardinality $n^2$, consists of the $n$ sign-change reflections $t_a:=(a,-a)$ for $a\in[\pm n]$, together with the $2\binom{n}{2}$ signed transpositions $s_{a,b}:=(a,b)(-a,-b)$ for $a,b\in[\pm n]$ with $|a|\neq|b|$~\cite[Proposition~8.1.5]{BjBr05}. Notice that $t_a=t_{-a}$ and $s_{a,b}=s_{b,a}=s_{-a,-b}$ whenever $|a|\neq|b|$.

For any $k\geq1$, let $\sgn:\sym_k^\Brm\to\{\pm 1\}$ be the group homomorphism defined by $\sgn(w)=(-1)^{\neg(w)}$, where $\neg(w)$ is the number of elements $i\in[k]$ such that $w(i)<0$. For $k\geq2$, we denote by $\sym_k^\Drm:=\ker(\sgn)$ the index-$2$ subgroup of $\sym_k^\Brm$ of \emph{even-signed permutations}, which is generated by all signed transpositions $s_{a,b}$ with $a,b\in[\pm k]$ and $|a|\neq|b|$~\cite[Section~8.2]{BjBr05}. Moreover, for any subgroup $W'$ of $W$ and any subset $B\subseteq[\pm n]$ satisfying $-B=B$, we denote by $W'|_B$ the subgroup of signed permutations $w\in W'$ such that $w(x)=x$ for all $x\notin B$.

Following~\cite[Definition~2.1]{Or00} and~\cite[Section~3.6]{Ma17}, a \emph{symmetric set partition} of $[\pm n]$ is a set partition $I$ of $[\pm n]$ such that $-B\in I$ whenever $B\in I$. Since $-B\in I$ and distinct blocks are disjoint, every block $B\in I$ is either \emph{symmetric} if $B=-B$, in which case $|B|=2k$ for some $k\geq 1$, or \emph{paired} if $B\cap(-B)=\emptyset$, forming an unordered pair $\{B,-B\}$ with $|B|=k\geq 1$. A \emph{marked $\Brm_n$-partition} is a symmetric set partition $I$ of $[\pm n]$ in which every symmetric block $B$ with $|B|\geq 4$ is assigned a label in $\{\Bsf,\Dsf\}$, while symmetric blocks of size $2$ are implicitly labeled $\Bsf$.\medskip

Our first goal is to describe the idempotent semilattice $P_W$ combinatorially in terms of marked $\Brm_n$-partitions.

\begin{pro}\label{070}
The idempotent semilattice $P_W$ is in $W$-equivariant bijection with the set of marked $\Brm_n$-partitions. Under this bijection, for $e\in P_W$, the reflection subgroup $W_e$ corresponding to a marked $\Brm_n$-partition $I$ decomposes as a direct product over the blocks of $I$, with:
\begin{itemize}
\item a factor isomorphic to $\sym_k$ on $B\cup(-B)$ for each paired pair $\{B,-B\}$ of size $|B|=k\geq 1$;
\item a factor isomorphic to $\sym_k^\Brm$ on $B$ for each symmetric block $B$ of size $2k$ with $k\geq 1$ labeled $\Bsf$;
\item a factor isomorphic to $\sym_k^\Drm$ on $B$ for each symmetric block $B$ of size $2k$ with $k\geq 2$ labeled $\Dsf$.
\end{itemize}
\end{pro}
Proposition~\ref{070} provides a combinatorial interpretation for the type-$\Brm$ Bell numbers $\operatorname{Bell}(\Brm_n)=|P_{\sym_n^\Brm}|$ ($2,\allowbreak8,\allowbreak38,\allowbreak218,\allowbreak1430,\allowbreak10514,\ldots$) in terms of marked $\Brm_n$-partitions, addressing the remark in~\cite[Section~3.6]{Ma17}. For example, when $n=2$, Table~\ref{072} lists the $8$ idempotents $e\in P_{\sym_2^\Brm}$ together with their corresponding marked $\Brm_2$-partitions $I$ and stabilizer subgroups $W_e$.\medskip
\begin{table}[t]\centering
$\begin{array}{c|c|c}
e&I&W_e\\\hline
1&\{\{1\},\{-1\},\{2\},\{-2\}\}&\{1\}\\[0.05cm]
b_{s_{1,2}}&\{\{1,2\},\{-1,-2\}\}&\langle s_{1,2}\rangle\simeq\sym_2\\[0.05cm]
b_{s_{1,-2}}&\{\{1,-2\},\{-1,2\}\}&\langle s_{1,-2}\rangle\simeq\sym_2\\[0.05cm]
b_{t_1}&\{\{1,-1\}_\Bsf,\{2\},\{-2\}\}&\langle t_1\rangle\simeq\sym_1^\Brm\\[0.05cm]
b_{t_2}&\{\{1\},\{-1\},\{2,-2\}_\Bsf\}&\langle t_2\rangle\simeq\sym_1^\Brm\\[0.05cm]
b_{t_1}b_{t_2}&\{\{1,-1\}_\Bsf,\{2,-2\}_\Bsf\}&\langle t_1,t_2\rangle\simeq\sym_1^\Brm\times\sym_1^\Brm\\[0.05cm]
b_{t_1}b_{s_{1,2}}&\{\{1,-1,2,-2\}_\Bsf\}&\langle t_1,s_{1,2}\rangle=\sym_2^\Brm \\[0.05cm]
b_{s_{1,2}}b_{s_{1,-2}}&\{\{1,-1,2,-2\}_\Dsf\}&\langle s_{1,2},s_{1,-2}\rangle=\sym_2^\Drm
\end{array}$
\caption{Idempotents $e\in P_{\sym_2^\Brm}$, marked $\Brm_2$-partitions $I$, and stabilizers $W_e$ for $n=2$.}\label{072}
\end{table}

Before proving Proposition~\ref{070}, we establish two technical lemmas on the reflection subgroups of $W$.
\begin{lem}\label{080}
Let $W'$ be a reflection subgroup of $W$, and let $I$ be the set partition of $[\pm n]$ into the $W'$-orbits $W'x=\{w(x)\mid w\in W'\}$ for $x\in[\pm n]$. Then $I$ is a symmetric set partition of $[\pm n]$. Moreover, if $B_1,\ldots,B_m\in I$ are representatives of the distinct pairs $\{B,-B\}$ with $B\in I$, then\begin{equation}\label{081}W'=W'|_{B_1\cup(-B_1)}\times\cdots\times W'|_{B_m\cup(-B_m)}.\end{equation}
\end{lem}
\begin{proof}
Since $w(-x)=-w(x)$ for all $w\in W'$ and $x\in[\pm n]$, we have $-W'x=W'(-x)$, so $I$ is a symmetric set partition of $[\pm n]$. Every reflection of $W$ moves either $\{i,-i\}$ or $\{i,-i,j,-j\}$ for some $i,j\in[n]$, so its support is contained in $B\cup(-B)$ for a single orbit $B\in I$. Since $W'$ is generated by reflections and the sets $B_i\cup(-B_i)$ are pairwise disjoint such that $[\pm n]=(B_1\cup(-B_1))\sqcup\cdots\sqcup(B_m\cup(-B_m))$, reflections supported on distinct sets $B_i\cup(-B_i)$ commute. Hence $W'$ decomposes as the stated direct product.
\end{proof}

\begin{lem}\label{075}
Let $W'$ be a reflection subgroup of $W$, let $B\subseteq[\pm n]$ be a $W'$-orbit, and let $G$ be the graph on vertex set $B$ whose edges are the pairs $\{a,b\}$ with $|a|\neq|b|$ such that $s_{a,b}\in W'$.
\begin{enumerate}
\item\label{076}If $\{a,b\}$ and $\{b,c\}$ are edges of $G$ with $|a|\neq|c|$, then $\{a,c\}$ is an edge of $G$ (triangle property). Consequently, every connected induced subgraph of $G$ on a subset $C\subseteq B$ satisfying $C\cap(-C)=\emptyset$ is complete.
\item\label{077}Suppose $W'$ contains $t_a$ for some $a\in B$. Then $B=-B$ and $t_b\in W'$ for all $b\in B$; moreover, for any $b,c\in B$ with $|b|\neq|c|$, the pair $\{b,c\}$ is an edge of $G$ if and only if $\{b,-c\}$ is an edge of $G$.
\item\label{078}If $W'$ contains no $t_a$ with $a\in B$, then $G$ is connected.
\item\label{079}If $W'$ contains $t_a$ for some $a\in B$, then the induced subgraph of $G$ on $C=B\cap[n]$ is connected.
\end{enumerate}
\end{lem}
\begin{proof}
\eqref{076}~Conjugating $s_{b,c}$ by $s_{a,b}$ yields $s_{a,c}\in W'$, so $\{a,c\}$ is an edge of $G$. If $C\subseteq B$ satisfies $C\cap(-C)=\emptyset$, then any two distinct vertices $x,y\in C$ satisfy $|x|\neq|y|$; hence any path between $x$ and $y$ in the connected subgraph induced by $C$ can be shortened to a path of length $1$ by the triangle property, so this subgraph is complete.

\eqref{077}~Since $t_a\in W'$ maps $a\in B$ to $-a$ and $B$ is a $W'$-orbit, we have $-a\in B$, and thus $B=-B$. For any $b\in B$, since $B$ is a $W'$-orbit, there exists $w\in W'$ with $w(a)=b$ and $w(-a)=-b$, whence $t_b=w t_a w^{-1}\in W'$. Moreover, for any $b,c\in B$ with $|b|\neq|c|$, conjugating $s_{b,c}$ by $t_c\in W'$ yields $s_{b,-c}$, so $\{b,c\}$ is an edge of $G$ if and only if $\{b,-c\}$ is an edge of $G$.

\eqref{078}~Let $a,b\in B$ and choose $w\in W'$ with $w(a)=b$. Write $w=r_1\cdots r_m$ as a product of reflections in $W'$. Since $B$ is a $W'$-orbit and $W'$ contains no $t_z$ with $z\in B$, each $r_i$ either fixes $B$ pointwise or equals $s_{x,y}$ for some edge $\{x,y\}$ of $G$. Applying $r_m,\ldots,r_1$ successively to $a$ therefore yields a path in $G$ from $a$ to $b$.

\eqref{079}~By~\eqref{077}, we have $B=C\cup(-C)$ and $t_x\in W'$ for all $x\in C$, and for distinct $x,y\in C$ we have $s_{x,y}\in W'$ if and only if $s_{x,-y}\in W'$. Let $b,c\in C$ and choose $w\in W'$ with $w(b)=c$. Since reflections supported outside $B$ fix $B$ pointwise and commute with those supported on $B$, we may assume $w$ is a product of reflections in $W'|_B$. Using $s_{x,-y}=t_x s_{x,y} t_x$ and $s_{x,y}t_z=t_{s_{x,y}(z)}s_{x,y}$ for $x,y,z\in C$, we write $w=ut$, where $u$ is a product of transpositions $s_{x,y}\in W'|_B$ with $x,y\in C$ and $t$ is a product of sign-change reflections $t_x$ with $x\in C$. Since $u$ preserves $C$ and $-C$ while $t(b)=\pm b$, the equality $w(b)=c\in C$ forces $t(b)=b$ and hence $u(b)=c$. Writing $u$ as a product of transpositions $s_{x,y}\in W'|_B$ with $x,y\in C$ produces a path in $G$ from $b$ to $c$ within $C$.
\end{proof}

\begin{proof}[Proof of Proposition~\ref{070}]
By Remark~\ref{067}, $P_W$ is in $W$-equivariant bijection with the set of reflection subgroups of $W$. Let $W'$ be a reflection subgroup of $W$, and let $I$ be its symmetric set partition of $W'$-orbits as in Lemma~\ref{080}, so that $W'$ decomposes as the direct product in~\eqref{081}.

Let $B\in I$ and let $G$ be the graph on vertex set $B$ associated with $W'$ as in Lemma~\ref{075}. If $B$ is paired, then $B\cap(-B)=\emptyset$, so $W'$ contains no $t_a$ with $a\in B$ by Lemma~\ref{075}\eqref{077}. Hence $G$ is connected by Lemma~\ref{075}\eqref{078} and therefore complete by Lemma~\ref{075}\eqref{076}, meaning that $s_{a,b}\in W'$ for all distinct $a,b\in B$. Since these are the only reflections of $W'$ supported on $B\cup(-B)$, restricting to $B$ gives $W'|_{B\cup(-B)}\simeq\sym_{|B|}$.

Suppose now that $B\in I$ is symmetric, and set $C=B\cap[n]$ with $|C|\geq1$, so that $B=C\cup(-C)$. If $W'$ contains $t_a$ for some $a\in B$, then by Lemma~\ref{075}\eqref{077} we have $t_b\in W'$ for all $b\in C$, and for distinct $b,c\in C$ we have $s_{b,c}\in W'$ if and only if $s_{b,-c}\in W'$. Moreover, the induced subgraph of $G$ on $C$ is connected by Lemma~\ref{075}\eqref{079} and hence complete by Lemma~\ref{075}\eqref{076}. Thus $W'|_B$ contains $t_b$, $s_{b,c}$, and $s_{b,-c}$ for all distinct $b,c\in C$, whence $W'|_B\simeq\sym_{|C|}^\Brm$; we assign $B$ the label $\Bsf$.

Suppose instead that $W'$ contains no $t_a$ with $a\in B$. Since $B=-B$ is a $W'$-orbit, we must have $|C|\geq2$, and every reflection of $W'$ supported on $B$ has the form $s_{a,b}$ with $a,b\in B$ and $|a|\neq|b|$. By Lemma~\ref{075}\eqref{078} and~\eqref{076}, $G$ is connected, has no edges of the form $\{x,-x\}$, is symmetric under $x\mapsto -x$ since $s_{a,b}=s_{-a,-b}$, and satisfies the triangle property. Consequently, for any $x\in B$, a shortest path in $G$ between $x$ and $-x$ has length $2$, say $x-z-(-x)$ for some $z\in B$ with $|z|\neq|x|$, so $\{x,z\}$, $\{z,-x\}$, $\{-x,-z\}$, and $\{-z,x\}$ are all edges of $G$. For any $y\in B\setminus\{\pm x,\pm z\}$, a shortest path from $y$ to $\{z,-z\}$ collapses by the triangle property to length $1$, so either $\{y,z\}$ or $\{y,-z\}$ is an edge; combining with the edges incident to $z$ or $-z$ yields both $\{y,x\}$ and $\{y,-x\}$. Thus $G$ contains all pairs $\{a,b\}$ with $|a|\neq|b|$, whence $W'|_B\simeq\sym_{|C|}^\Drm$; we assign $B$ the label $\Dsf$.

Conversely, every marked $\Brm_n$-partition uniquely determines such a direct product of reflection subgroups on disjoint coordinate supports, and conjugation by $w\in W$ maps each $W'$-orbit $B$ to $w(B)$ while preserving the labels $\Bsf$ and $\Dsf$, establishing the $W$-equivariant bijection.
\end{proof}

\begin{crl}\label{082}
With the convention $|P_{\sym_0^\Brm}|=1$, the exponential generating function for the type-$\Brm$ Bell numbers is\[\sum_{n\geq 0}|P_{\sym_n^\Brm}|\frac{x^n}{n!}=\exp\!\Bigg(\frac{e^{2x}-1}{2}+2e^x-x-2\Bigg).\]Moreover, for every $n\geq 0$, these numbers satisfy the recurrence\[|P_{\sym_{n+1}^\Brm}|=2|P_{\sym_n^\Brm}|+\sum_{k=0}^{n-1}\binom{n}{k}(2^{n-k}+2)|P_{\sym_k^\Brm}|.\]
\end{crl}
\begin{proof}
By Proposition~\ref{070}, $|P_{\sym_n^\Brm}|$ equals the number of marked $\Brm_n$-partitions. Each marked $\Brm_n$-partition projects to a set partition of $[n]$ via $B\mapsto\{|x|\mid x\in B\}$. On a block $C\subseteq[n]$ of size $k$, choosing a paired block $\{B,-B\}$ amounts to picking one sign for each $c\in C$ up to overall negation, giving $2^k/2=2^{k-1}$ choices for $k\geq 1$; choosing a $\Bsf$-block gives $1$ choice for $k\geq 1$; and choosing a $\Dsf$-block gives $1$ choice for $k\geq 2$. Define $f:\NN\to\QQ$ by $f(1)=2$ and $f(k)=2^{k-1}+2$ for $k\geq 2$, so that $f(|C|)$ is the number of choices on a block $C\subseteq[n]$, and define $h:\NN_0\to\QQ$ by $h(0)=1$ and for $n\geq 1$ by\[h(n)=\sum_{\{C_1,\ldots,C_m\}}f(|C_1|)\cdots f(|C_m|),\]summed over all set partitions $\{C_1,\ldots,C_m\}$ of $[n]$. Since the choices on distinct blocks are independent, we have $h(n)=|P_{\sym_n^\Brm}|$. By the exponential formula~\cite[Corollary~5.1.6]{St99},\[\sum_{n\geq 0}|P_{\sym_n^\Brm}|\frac{x^n}{n!}=\exp\!\Bigg(\sum_{k\geq 1}f(k)\frac{x^k}{k!}\Bigg)=\exp\!\Bigg(\sum_{k\geq 1}\frac{2^{k-1}+1}{k!}x^k+\sum_{k\geq 2}\frac{1}{k!}x^k\Bigg)=\exp\!\Bigg(\frac{e^{2x}-1}{2}+2e^x-x-2\Bigg).\]Finally, by~\cite[Proposition~5.1.7]{St99}, for every $n\geq0$ we obtain\[|P_{\sym_{n+1}^\Brm}|=\sum_{k=0}^{n}\binom{n}{k}f(n+1-k)|P_{\sym_k^\Brm}|=2|P_{\sym_n^\Brm}|+\sum_{k=0}^{n-1}\binom{n}{k}(2^{n-k}+2)|P_{\sym_k^\Brm}|.\]
\end{proof}

Our next goal is to describe the $\D$-classes and maximal subgroups of $U_W$. To this end, given an idempotent $e\in P_W$ corresponding to a marked $\Brm_n$-partition $I$, we denote by $a_k$ the number of paired pairs $\{B,-B\}$ in $I$ of size $|B|=k$ for $k\geq 1$, by $b_k$ the number of $\Bsf$-blocks of size $2k$ for $k\geq 1$, and by $d_k$ the number of $\Dsf$-blocks of size $2k$ for $k\geq 2$, so that $\sum_{k\geq 1}k(a_k+b_k)+\sum_{k\geq 2}kd_k=n$. We also adopt the convention $\sym_0=\sym_0^\Brm=\{1\}$.
\begin{thm}\label{071}
Two idempotents $e,e'\in P_W$ are $\D$-equivalent in $U_W$ if and only if their marked $\Brm_n$-partitions have the same multiplicity sequences $(a_k)$, $(b_k)$, and $(d_k)$. Moreover, the maximal subgroup $\Omega_e$ is given by
\[\Omega_e\simeq\Bigg(\prod_{k\geq1}\sym_{a_k}^\Brm\Bigg)\times\Bigg(\prod_{k\geq1}\sym_{b_k}\Bigg)\times\Bigg(\prod_{k\geq 2}\sym_{d_k}^\Brm\Bigg).\]
\end{thm}

Before proving Theorem~\ref{071}, we establish two technical lemmas describing the direct-product decomposition of $N_W(W_e)$ and the quotients arising from each block type. For an idempotent $e\in P_W$ corresponding to a marked $\Brm_n$-partition $I$, let $\{A_{k,1},-A_{k,1}\},\ldots,\{A_{k,a_k},-A_{k,a_k}\}$ be the paired pairs of $I$ with $|A_{k,i}|=k$ for $k\geq1$, let $B_{k,1},\ldots,B_{k,b_k}$ be the $\Bsf$-blocks of size $2k$ for $k\geq1$, and let $D_{k,1},\ldots,D_{k,d_k}$ be the $\Dsf$-blocks of size $2k$ for $k\geq 2$. Set\[X_k^A=\bigcup_{i=1}^{a_k}(A_{k,i}\cup(-A_{k,i}))\,,\qquad X_k^B=\bigcup_{i=1}^{b_k}B_{k,i}\,,\qquad X_k^D=\bigcup_{i=1}^{d_k}D_{k,i}\,,\]and write\begin{gather*}
W_{e,k}^A=W_e|_{X_k^A}\,,\qquad W_{e,k}^B=W_e|_{X_k^B}\,,\qquad W_{e,k}^D=W_e|_{X_k^D}\,,\\[0.2cm]N_{e,k}^A=N_W(W_e)|_{X_k^A}\,,\qquad N_{e,k}^B=N_W(W_e)|_{X_k^B}\,,\qquad N_{e,k}^D=N_W(W_e)|_{X_k^D}\,.
\end{gather*}

\begin{lem}\label{083}
Both $W_e$ and $N_W(W_e)$ decompose as direct products over the supports $X_k^A$, $X_k^B$, and $X_k^D$:\[W_e=\Bigg(\prod_{k\geq1}W_{e,k}^A\Bigg)\times\Bigg(\prod_{k\geq1}W_{e,k}^B\Bigg)\times\Bigg(\prod_{k\geq2}W_{e,k}^D\Bigg),\qquad N_W(W_e)=\Bigg(\prod_{k\geq1}N_{e,k}^A\Bigg)\times\Bigg(\prod_{k\geq1}N_{e,k}^B\Bigg)\times\Bigg(\prod_{k\geq2}N_{e,k}^D\Bigg).\]
\end{lem}
\begin{proof}
Grouping the direct factors of $W_e$ in Proposition~\ref{070} by block type and size gives the stated decomposition of $W_e$, with $W_{e,k}^A\simeq\sym_k^{a_k}$, $W_{e,k}^B\simeq(\sym_k^\Brm)^{b_k}$, and $W_{e,k}^D\simeq(\sym_k^\Drm)^{d_k}$. Moreover, by Corollary~\ref{045} and the $W$-equivariant bijection of Proposition~\ref{070}, an element $w\in W$ belongs to $N_W(W_e)=N_W(e)$ if and only if $w(I)=I$, meaning that $w$ permutes the blocks of $I$ while preserving their size, symmetry, and label. Consequently, $w$ preserves each of the pairwise disjoint sets $X_k^A$, $X_k^B$, and $X_k^D$, all of which satisfy $-X=X$. For each such set $X$, let $w_X\in W$ be the signed permutation that coincides with $w$ on $X$ and fixes all elements outside $X$. Then $w_X$ permutes the blocks of $I$ contained in $X$ just as $w$ does and fixes all blocks outside $X$, so $w_X(I)=I$ and hence $w_X\in N_W(W_e)|_X$. Since $w$ is the product of these commuting elements $w_X$, we obtain the stated direct product decomposition of $N_W(W_e)$.
\end{proof}

\begin{lem}\label{084}
With the notation above, the following statements hold:
\begin{enumerate}
\item\label{085} For every $k\geq1$, we have $N_{e,k}^A/W_{e,k}^A\simeq\sym_{a_k}^\Brm$.
\item\label{086} For every $k\geq1$, we have $N_{e,k}^B/W_{e,k}^B\simeq\sym_{b_k}$.
\item\label{087} For every $k\geq2$, we have $N_{e,k}^D/W_{e,k}^D\simeq\sym_{d_k}^\Brm$.
\end{enumerate}
\end{lem}
\begin{proof}
Note that~\eqref{085}, \eqref{086}, and~\eqref{087} hold trivially when $a_k=0$, $b_k=0$, or $d_k=0$, respectively, so we assume $a_k,b_k,d_k\geq 1$ in what follows.

\eqref{085}~Since every $w\in N_{e,k}^A$ satisfies $w(I)=I$ and $w(X_k^A)=X_k^A$, it permutes the $2a_k$ blocks $\pm A_{k,1},\ldots,\pm A_{k,a_k}$ with $w(-A_{k,i})=-w(A_{k,i})$. Define $\phi:N_{e,k}^A\to\sym_{a_k}^\Brm$ by setting $\phi(w)(\pm i)=\pm\varepsilon j$ whenever $w(A_{k,i})=\varepsilon A_{k,j}$ for $i,j\in[a_k]$ and $\varepsilon\in\{\pm 1\}$. If $v(A_{k,i})=\varepsilon A_{k,j}$ and $u(A_{k,j})=\delta A_{k,m}$, then $(uv)(A_{k,i})=\varepsilon\delta A_{k,m}$, which proves that $\phi$ is a group homomorphism. Its kernel consists of those $w\in N_{e,k}^A$ satisfying $w(A_{k,i})=A_{k,i}$ for all $i\in[a_k]$. Since any such $w$ factors as a product of signed permutations supported on each $A_{k,i}\cup(-A_{k,i})$ that preserve $A_{k,i}$, and $W_e|_{A_{k,i}\cup(-A_{k,i})}\simeq\sym_k$ contains all such permutations by Proposition~\ref{070}, we obtain $\ker(\phi)=W_{e,k}^A$. To see that $\phi$ is surjective, write $A_{k,i}=\{x_{i,1},\ldots,x_{i,k}\}$ for each $i\in[a_k]$. For any $\sigma\in\sym_{a_k}^\Brm$, define $w\in W|_{X_k^A}$ by $w(x_{i,r})=\varepsilon x_{j,r}$ and $w(-x_{i,r})=-\varepsilon x_{j,r}$ whenever $\sigma(i)=\varepsilon j$ with $j\in[a_k]$ and $\varepsilon\in\{\pm 1\}$. Then $w(A_{k,i})=\varepsilon A_{k,j}$ for all $i\in[a_k]$, so $w(I)=I$ and hence $w\in N_{e,k}^A$ with $\phi(w)=\sigma$. Thus, by the first isomorphism theorem, $N_{e,k}^A/W_{e,k}^A\simeq\sym_{a_k}^\Brm$.

\eqref{086}~Similarly, every $w\in N_{e,k}^B$ permutes the $b_k$ blocks $B_{k,1},\ldots,B_{k,b_k}$, defining a group homomorphism $\psi:N_{e,k}^B\to\sym_{b_k}$ by $w(B_{k,i})=B_{k,\psi(w)(i)}$. Its kernel consists of those $w\in N_{e,k}^B$ satisfying $w(B_{k,i})=B_{k,i}$ for all $i\in[b_k]$, which equals $W_{e,k}^B$ because $W_e|_{B_{k,i}}=W|_{B_{k,i}}\simeq\sym_k^\Brm$ by Proposition~\ref{070}. Writing $B_{k,i}\cap[n]=\{y_{i,1},\ldots,y_{i,k}\}$ for each $i\in[b_k]$, any $\sigma\in\sym_{b_k}$ is the image of the element $w\in W|_{X_k^B}$ defined by $w(\pm y_{i,r})=\pm y_{\sigma(i),r}$, which satisfies $w(I)=I$ and hence lies in $N_{e,k}^B$. Hence $\psi$ is surjective and, by the first isomorphism theorem, $N_{e,k}^B/W_{e,k}^B\simeq\sym_{b_k}$.

\eqref{087}~Finally, every $w\in N_{e,k}^D$ permutes the $d_k$ blocks $D_{k,1},\ldots,D_{k,d_k}$, determining a unique $\sigma_w\in\sym_{d_k}$ such that $w(D_{k,i})=D_{k,\sigma_w(i)}$ for all $i\in[d_k]$. Writing $E_{k,i}:=D_{k,i}\cap[n]$, set $\varepsilon_i(w)=1$ if $|\{x\in E_{k,i}\mid w(x)<0\}|$ is even and $\varepsilon_i(w)=-1$ otherwise, and define $\theta:N_{e,k}^D\to\sym_{d_k}^\Brm$ by $\theta(w)(\pm i)=\pm\varepsilon_i(w)\sigma_w(i)$ for $i\in[d_k]$. For any $u,v\in N_{e,k}^D$ and $i\in[d_k]$, set $j=\sigma_v(i)$. As $x$ runs over $E_{k,i}$, the element $|v(x)|$ runs bijectively over $E_{k,j}$, and $(uv)(x)<0$ if and only if exactly one of $v(x)<0$ and $u(|v(x)|)<0$ holds. Hence the number of sign changes of $uv$ on $E_{k,i}$ has the same parity as the sum of those of $v$ on $E_{k,i}$ and $u$ on $E_{k,j}$, so $\varepsilon_i(uv)=\varepsilon_i(v)\varepsilon_j(u)$ and $\theta(uv)(i)=\theta(u)(\theta(v)(i))$; thus $\theta$ is a group homomorphism. Moreover, $w\in\ker(\theta)$ if and only if $\sigma_w=1$ and $\varepsilon_i(w)=1$ for all $i\in[d_k]$, which means that $w|_{D_{k,i}}\in W_e|_{D_{k,i}}\simeq\sym_k^\Drm$ for every $i\in[d_k]$ by Proposition~\ref{070}; hence $\ker(\theta)=W_{e,k}^D$. To see that $\theta$ is surjective, write $E_{k,i}=\{z_{i,1},\ldots,z_{i,k}\}$ for each $i\in[d_k]$. For any $\sigma\in\sym_{d_k}^\Brm$ with $\sigma(i)=\varepsilon_i j_i$, where $j_i\in[d_k]$ and $\varepsilon_i\in\{\pm 1\}$, define $w\in W|_{X_k^D}$ by $w(\pm z_{i,1})=\pm\varepsilon_i z_{j_i,1}$ and $w(\pm z_{i,r})=\pm z_{j_i,r}$ for $2\leq r\leq k$. Then $w(D_{k,i})=D_{k,j_i}$ for all $i\in[d_k]$, so $w(I)=I$ and hence $w\in N_{e,k}^D$ with $\theta(w)=\sigma$. Therefore, by the first isomorphism theorem, $N_{e,k}^D/W_{e,k}^D\simeq\sym_{d_k}^\Brm$.
\end{proof}

\begin{proof}[Proof of Theorem~\ref{071}]
By Proposition~\ref{018} and the $W$-equivariant bijection of Proposition~\ref{070}, we have $e\equiv_\D e'$ if and only if the marked $\Brm_n$-partitions $I$ and $I'$ corresponding to $e$ and $e'$ satisfy $I'=w(I)$ for some $w\in W$, where $w$ acts on $I$ by sending each block $B$ to $w(B)$ and preserving the labels $\Bsf$ and $\Dsf$. Since $w$ is a bijection satisfying $w(-x)=-w(x)$, it preserves block sizes, symmetry, and labels, so $I$ and $I'$ have the same multiplicity sequences $(a_k)$, $(b_k)$, and $(d_k)$. Conversely, any two marked $\Brm_n$-partitions with the same multiplicities $(a_k)$, $(b_k)$, and $(d_k)$ are carried to each other by a signed permutation in $W$.

For the maximal subgroup, Corollary~\ref{045} and Lemma~\ref{083} yield\[\Omega_e\simeq N_W(W_e)/W_e\simeq\Bigg(\prod_{k\geq1}N_{e,k}^A/W_{e,k}^A\Bigg)\times\Bigg(\prod_{k\geq1}N_{e,k}^B/W_{e,k}^B\Bigg)\times\Bigg(\prod_{k\geq2}N_{e,k}^D/W_{e,k}^D\Bigg).\]Applying Lemma~\ref{084} to each quotient factor immediately gives the desired isomorphism.
\end{proof}

\begin{exm}
For $W=\sym_2^\Brm$, the $8$ idempotents listed in Table~\ref{072} partition into $6$ $\D$-classes according to Theorem~\ref{071}, as summarized in Table~\ref{088}. Since each $\D$-class has cardinality $n_e^2|\Omega_e|$, we obtain $|U_{\sym_2^\Brm}|=8+8+8+2+2+1=29$. Moreover, by Subsection~\ref{057}, over any field $\ring$ with $\chr(\ring)\neq 2$,\[\ring\langle U_{\sym_2^\Brm}\rangle\simeq\ring\langle\sym_2^\Brm\rangle\oplus M_2\bigl(\ring\langle\sym_1^\Brm\rangle\bigr)^{\oplus 2}\oplus\ring\langle\sym_2\rangle\oplus\ring\langle\sym_1^\Brm\rangle\oplus\ring.\]
\begin{table}[t]\centering
$\begin{array}{cccc}\hline
\text{Nonzero multiplicities}&\Omega_e&|\Omega_e|&n_e\\\hline\\[-0.35cm]
a_1=2&\sym_2^\Brm&8&1\\[0.05cm]
a_2=1&\sym_1^\Brm&2&2\\[0.05cm]
a_1=1,\,b_1=1&\sym_1^\Brm\times\sym_1\simeq\sym_1^\Brm&2&2\\[0.05cm]
b_1=2&\sym_2&2&1\\[0.05cm]
d_2=1&\sym_1^\Brm&2&1\\[0.05cm]
b_2=1&\sym_1&1&1\\[0.04cm]
\hline\end{array}$
\caption{The $6$ $\D$-classes of $U_{\sym_2^\Brm}$ and their maximal subgroups.}\label{088}
\end{table}

To illustrate a larger example involving all three block types simultaneously, consider $W=\sym_{10}^\Brm$ and the idempotent $e\in P_W$ corresponding to the marked $\Brm_{10}$-partition\[I=\bigl\{\{1,-2\},\{-1,2\},\{3,4\},\{-3,-4\},\{5,-5\}_\Bsf,\{6,-6\}_\Bsf,\{7,-7,8,-8\}_\Dsf,\{9,-9,10,-10\}_\Dsf\bigr\}.\]Its nonzero multiplicities are $a_2=2$, $b_1=2$, and $d_2=2$. By Proposition~\ref{070} and Theorem~\ref{071}, the corresponding reflection subgroup and maximal subgroup at $e$ are\[W_e\simeq\sym_2^2\times(\sym_1^\Brm)^2\times(\sym_2^\Drm)^2\qquad\text{and}\qquad \Omega_e\simeq\sym_2^\Brm\times\sym_2\times\sym_2^\Brm.\]
\end{exm}

\begin{crl}\label{073}
Let $\ring$ be a field whose characteristic does not divide $2^nn!$. Then $\ring\langle U_W\rangle$ is split semisimple over $\ring$. The same holds for $HU_W(\bar{p},\bar{q})$ whenever the parameters $p_r$ admit conjugation-invariant square roots in $\ring^\times$.
\end{crl}
\begin{proof}
By Theorem~\ref{071}, every maximal subgroup $\Omega_e$ of $U_W$ is a direct product of symmetric groups $\sym_m$ and hyperoctahedral groups $\sym_m^\Brm$ with $m\leq n$. Since $\chr(\ring)\nmid2^nn!$ and $|\Omega_e|$ divides $|W|=2^nn!$, Maschke's theorem ensures that each $\ring\langle\Omega_e\rangle$ is semisimple. Moreover, by~\cite[Corollary~4.4.9]{JaKe85}, every field is a splitting field for $\sym_m$ and $\sym_m^\Brm\simeq\sym_2\wr\sym_m$, and hence for their direct products $\Omega_e$~\cite[Theorem~10.33]{CuRe81}. Thus each $\ring\langle\Omega_e\rangle$ is split semisimple over $\ring$, and so is $\ring\langle U_W\rangle\simeq\bigoplus_{e\in D}M_{n_e}(\ring\langle\Omega_e\rangle)$ by Subsection~\ref{057}. The final assertion follows from Corollary~\ref{056}.
\end{proof}

\begin{crl}\label{074}
Let $\ring$ be any commutative ring with unit. Then $\ring\langle U_W\rangle$ is a cellular $\ring$-algebra. The same holds for $HU_W(\bar{p},\bar{q})$ whenever the parameters $p_r$ admit conjugation-invariant square roots in $\ring^\times$.
\end{crl}
\begin{proof}
We apply the cellularity criterion for twisted semigroup algebras~\cite[Corollary~6]{Wi07} to $\ring\langle U_W\rangle$, regarded as a twisted monoid algebra with trivial twisting. Since $U_W$ is a finite inverse monoid by Proposition~\ref{008}, the inversion map $g\mapsto g^*$ is an anti-involution on $U_W$. Moreover, by Proposition~\ref{018}, each $\D$-class of $U_W$ contains an idempotent $e\in P_W$, which satisfies $e^*=e$.

For each $e\in D$, since $U_W$ is an inverse monoid, the maximal subgroup $\H_e\simeq\Omega_e$ is preserved by $*$ and its restriction to $\ring\langle\H_e\rangle\simeq\ring\langle\Omega_e\rangle$ is the standard inversion anti-involution $x\mapsto x^{-1}$~\cite[Corollary~3.6]{St16}. By Theorem~\ref{071}, $\Omega_e$ is a finite direct product of symmetric groups $\sym_m$ and hyperoctahedral groups $\sym_m^\Brm$. Over any commutative ring $\ring$ with unit, $\ring\langle\sym_m\rangle$ is cellular with respect to $x\mapsto x^{-1}$ by~\cite[Example~(1.2)]{GrLe96}. Likewise, $\ring\langle\sym_m^\Brm\rangle$ is the specialization at $q=1$, $Q_1=1$, $Q_2=-1$ of the Ariki--Koike algebra of type $\Brm_m$, which is cellular over $\ring$ with respect to the anti-involution fixing the Coxeter generators~\cite[Theorem~5.5]{GrLe96}, \cite[Theorem~3.26]{DiJaMa98}; at this specialization, that anti-involution coincides with $x\mapsto x^{-1}$. Since the tensor product of cellular algebras is cellular with respect to the tensor product of their anti-involutions~\cite[Subsection~3.2]{GeGo13}, each $\ring\langle\Omega_e\rangle$ is cellular with respect to $x\mapsto x^{-1}$. Therefore $\ring\langle U_W\rangle$ is cellular by~\cite[Corollary~6]{Wi07}. The final assertion follows directly from Corollary~\ref{056}.
\end{proof}

\begin{rem}\label{115}
It was shown in~\cite[Theorem~1.1]{OrSaSchZa25} that the submonoids of $U_{\sym_n}$ containing $\sym_n$ (cf.\ Remark~\ref{091}) form a distributive lattice under union and intersection. However, this result fails in type $\Brm_n$ for all $n\geq2$. Indeed, since $N_1=\langle t_1,\ldots,t_n\rangle$ and $N_2=\sym_n^\Drm$ are proper normal reflection subgroups of $W$, the sets $S_i=\{ew\in U_W\mid W_e\subseteq N_i\}$, for $i=1,2$, are submonoids of $U_W$, both containing $W$ because $W_1=\{1\}$. Yet the elements $b_{t_1}\in S_1$ and $b_{s_{1,2}}\in S_2$ satisfy $b_{t_1}b_{s_{1,2}}\notin S_1\cup S_2$, so $S_1\cup S_2$ is not a submonoid.
\end{rem}

\subsection{Type $\Drm_n$}\label{110}

Let $(W,S)$ be the Coxeter system of type $\Drm_n$ for $n\geq2$. We identify $W$ with the subgroup $\sym_n^\Drm$ of $\sym_n^\Brm$ of order $2^{n-1}n!$ consisting of all even-signed permutations of $[\pm n]$~\cite[Section~8.2]{BjBr05}. Its set of reflections $R$, of cardinality $2\binom{n}{2}=n(n-1)$, consists of all signed transpositions $s_{a,b}$ with $a,b\in[\pm n]$ and $|a|\neq|b|$. Following~\cite[Section~3.6]{Ma17}, we define a \emph{$\Drm_n$-partition} to be a symmetric set partition of $[\pm n]$ containing no symmetric block of size $2$.\medskip

Our first result for type $\Drm_n$ follows directly from Proposition~\ref{070}.

\begin{pro}\label{089}
The idempotent semilattice $P_W$ is in $W$-equivariant bijection with the set of $\Drm_n$-partitions. Under this bijection, for $e\in P_W$, the reflection subgroup $W_e$ corresponding to a $\Drm_n$-partition $I$ decomposes as a direct product over the blocks of $I$, with:
\begin{itemize}
\item a factor isomorphic to $\sym_k$ on $B\cup(-B)$ for each paired pair $\{B,-B\}$ of size $|B|=k\geq 1$;
\item a factor isomorphic to $\sym_k^\Drm$ on $B$ for each symmetric block $B$ of size $2k$ with $k\geq 2$.
\end{itemize}
\end{pro}
\begin{proof}
Since $W$ is the reflection subgroup of $\sym_n^\Brm$ generated by all signed transpositions $s_{a,b}$, the reflection subgroups of $W$ are precisely the reflection subgroups of $\sym_n^\Brm$ containing no sign-change reflection $t_a$. By Proposition~\ref{070}, these correspond $W$-equivariantly to the marked $\Brm_n$-partitions having no $\Bsf$-blocks, that is, the symmetric set partitions of $[\pm n]$ with no symmetric block of size $2$, in which every symmetric block is automatically labeled $\Dsf$.
\end{proof}

As shown in~\cite[Section~3.6]{Ma17}, with the convention $|P_{\sym_0^\Drm}|=|P_{\sym_1^\Drm}|=1$, the exponential generating function for the type-$\Drm$ Bell numbers $|P_{\sym_n^\Drm}|$ ($1,1,4,15,75,428,2781,\ldots$)~\cite[\href{https://oeis.org/A086365}{A086365}]{OEIS} is\[\sum_{n\geq 0}|P_{\sym_n^\Drm}|\frac{x^n}{n!}=\exp\!\Bigg(\frac{e^{2x}-1}{2}+e^x-x-1\Bigg),\]and by~\cite[Proposition~5.1.7]{St99}, for every $n\geq0$, they satisfy the recurrence\[|P_{\sym_{n+1}^\Drm}|=|P_{\sym_n^\Drm}|+\sum_{k=0}^{n-1}\binom{n}{k}(2^{n-k}+1)|P_{\sym_k^\Drm}|.\]

We next determine the $\D$-classes and maximal subgroups of $U_W$. Given $e\in P_W$ corresponding to a $\Drm_n$-partition $I$, let $a_k$ for $k\geq 1$ be the number of paired pairs $\{B,-B\}$ of $I$ with $|B|=k$, and let $d_k$ for $k\geq 2$ be the number of symmetric blocks of $I$ of size $2k$, so that $\sum_{k\geq 1}ka_k+\sum_{k\geq 2}kd_k=n$. We say that $I$ is \emph{even-paired} if $d_k=0$ for all $k\geq2$ and $a_k=0$ for all odd $k\geq1$. Note that for any paired block $B$ of even size $2m$, we have $|B\cap(-[n])|+|(-B)\cap(-[n])|=|B\cap(-[n])|+|B\cap[n]|=|B|=2m$, so $(-1)^{|B\cap(-[n])|}=(-1)^{|(-B)\cap(-[n])|}$ is independent of the choice of representative $B$ in $\{B,-B\}$. Hence, for an even-paired $\Drm_n$-partition $I$, we may define\[\pi(I)=\prod_{\{B,-B\}\in I}(-1)^{|B\cap(-[n])|}\in\{\pm 1\}.\]Moreover, we denote by $K_e$ the subgroup of $(\prod_{k\text{ odd}}\sym_{a_k}^\Brm)\times(\prod_{m\geq 2}\sym_{d_m}^\Brm)$ consisting of all tuples $\bigl((h_k)_{k\text{ odd}},(h'_m)_{m\geq 2}\bigr)$ satisfying the condition\begin{equation}\label{096}\prod_{k\text{ odd}}\sgn(h_k)\prod_{m\geq 2}\sgn(h'_m)=1.\end{equation}

\begin{thm}\label{090}
Let $e,e'\in P_W$ correspond to $\Drm_n$-partitions $I$ and $I'$. Then $e$ and $e'$ are $\D$-equivalent in $U_W$ if and only if $I$ and $I'$ have the same multiplicity sequences $(a_k)$ and $(d_k)$ and, in addition, $\pi(I)=\pi(I')$ whenever $I$ is even-paired. Moreover, if $I$ is even-paired, then\begin{equation}\label{094}\Omega_e\simeq\prod_{k\text{ even}}\sym_{a_k}^\Brm,\end{equation}and otherwise,\begin{equation}\label{095}\Omega_e\simeq\Bigg(\prod_{k\text{ even}}\sym_{a_k}^\Brm\Bigg)\times K_e.\end{equation}
\end{thm}
\begin{proof}
Set $\tilde{W}:=\sym_n^\Brm$, so that $W=\ker(\sgn)$. For the maximal subgroup $\Omega_e$, since $W_e\leq W\leq\tilde{W}$, we have $W_e\leq N_W(W_e)=N_{\tilde{W}}(W_e)\cap W=N_{\tilde{W}}(W_e)\cap\ker(\sgn)=\ker(\sgn|_{N_{\tilde{W}}(W_e)})$. Hence, the restriction of $\sgn$ to $N_{\tilde{W}}(W_e)$ descends to a homomorphism $\bar{\sgn}:N_{\tilde{W}}(W_e)/W_e\to\{\pm 1\}$ whose kernel is $N_W(W_e)/W_e\simeq\Omega_e$ by Corollary~\ref{045}. Viewing $I$ as a marked $\Brm_n$-partition with $b_k=0$ for all $k\geq1$, Theorem~\ref{071} and Lemma~\ref{084} identify\[N_{\tilde{W}}(W_e)/W_e\simeq\Bigg(\prod_{k\geq1}\sym_{a_k}^\Brm\Bigg)\times\Bigg(\prod_{k\geq2}\sym_{d_k}^\Brm\Bigg),\quad\text{where}\quad\sym_{a_k}^\Brm\simeq N_{e,k}^A/W_{e,k}^A\quad\text{and}\quad\sym_{d_k}^\Brm\simeq N_{e,k}^D/W_{e,k}^D.\]Under this identification, using the notation of the proof of Lemma~\ref{084}\eqref{085}, any $\sigma\in\sym_{a_k}^\Brm$ with $\sigma(i)=\varepsilon_i j_i$ is represented by the element $w\in N_{e,k}^A$ defined by $w(x_{i,r})=\varepsilon_i x_{j_i,r}$. Writing $x_{i,r}=\delta_{i,r}|x_{i,r}|$ with $\delta_{i,r}\in\{\pm1\}$ for $i\in[a_k]$ and $r\in[k]$, we have $w(|x_{i,r}|)=w(\delta_{i,r}x_{i,r})=\delta_{i,r}\varepsilon_i x_{j_i,r}=\varepsilon_i\delta_{i,r}\delta_{j_i,r}|x_{j_i,r}|$. Since $w$ fixes all elements outside $X_k^A$ and the positive elements of $X_k^A$ are precisely the $|x_{i,r}|$, the elements of $[n]$ mapped to negative integers by $w$ are those $|x_{i,r}|$ with $\varepsilon_i\delta_{i,r}\delta_{j_i,r}=-1$. Because $i\mapsto j_i$ is a bijection on $[a_k]$, we have\[\bar{\sgn}(\sigma)=\sgn(w)=\prod_{i=1}^{a_k}\prod_{r=1}^k \varepsilon_i\delta_{i,r}\delta_{j_i,r}=\prod_{i=1}^{a_k}\Bigg(\varepsilon_i^k\prod_{r=1}^k\delta_{i,r}^2\Bigg)=\Bigg(\prod_{i=1}^{a_k}\varepsilon_i\Bigg)^k=\sgn(\sigma)^k.\]Hence $\bar{\sgn}$ is trivial on $\sym_{a_k}^\Brm$ when $k$ is even and equals $\sgn$ on $\sym_{a_k}^\Brm$ when $k$ is odd.

Similarly, using the notation of the proof of Lemma~\ref{084}\eqref{087}, any $w\in N_{e,k}^D$ fixes all elements outside $X_k^D$ and the positive elements of $X_k^D$ form the disjoint union $E_{k,1}\sqcup\cdots\sqcup E_{k,d_k}$. Thus\[\neg(w)=\sum_{i=1}^{d_k}|\{x\in E_{k,i}\mid w(x)<0\}|,\quad\text{and hence}\quad \bar{\sgn}(\theta(w))=\sgn(w)=\prod_{i=1}^{d_k}\varepsilon_i(w).\]Because $\theta(w)(i)=\varepsilon_i(w)\sigma_w(i)$ with $\sigma_w(i)>0$ for each $i\in[d_k]$, we also have $\prod_{i=1}^{d_k}\varepsilon_i(w)=\sgn(\theta(w))$. Consequently, $\bar{\sgn}(\theta(w))=\sgn(w)=\sgn(\theta(w))$, so $\bar{\sgn}$ equals $\sgn$ on $\sym_{d_k}^\Brm$. Hence, under this identification, for any\[g\in\prod_{k\text{ even}}\sym_{a_k}^\Brm\quad\text{and}\quad h=((h_k)_{k\text{ odd}},(h'_m)_{m\geq 2})\in\Bigg(\prod_{k\text{ odd}}\sym_{a_k}^\Brm\Bigg)\times\Bigg(\prod_{m\geq2}\sym_{d_m}^\Brm\Bigg),\]we have\[\bar{\sgn}(g,h)=\prod_{k\text{ odd}}\sgn(h_k)\prod_{m\geq 2}\sgn(h'_m).\]If $I$ is even-paired, then $a_k=0$ for all odd $k\geq 1$ and $d_m=0$ for all $m\geq2$, so every factor in $\bar{\sgn}(g,h)$ is trivial and~\eqref{094} holds. Otherwise, at least one factor $\sym_{a_k}^\Brm$ with $k$ odd and $a_k\geq 1$, or $\sym_{d_m}^\Brm$ with $m\geq 2$ and $d_m\geq 1$, is nontrivial. Choosing an element $x$ with $\sgn(x)=-1$ in that factor and the identity in all others yields $\bar{\sgn}(g,h)=-1$, so $\bar{\sgn}$ is surjective onto $\{\pm1\}$. Moreover, $\bar{\sgn}(g,h)=1$ imposes no condition on $g$ and requires precisely~\eqref{096}, that is, $h\in K_e$, yielding~\eqref{095}.

To characterize $\D$-equivalence, by Proposition~\ref{018} and Proposition~\ref{089}, $e\equiv_\D e'$ in $U_W$ if and only if $I'=w(I)$ for some $w\in W$. In particular, $I$ and $I'$ must have the same multiplicities $(a_k)$ and $(d_k)$. Conversely, suppose $I$ and $I'$ have the same multiplicities $(a_k)$ and $(d_k)$; by Theorem~\ref{071}, there exists $w\in\tilde{W}$ such that $I'=w(I)$. If $I$ is not even-paired, then as shown above $\bar{\sgn}$ is surjective, so there exists $u\in N_{\tilde{W}}(W_e)=N_{\tilde{W}}(e)$ with $\sgn(u)=-1$. If $\sgn(w)=1$, then $w\in W$; if $\sgn(w)=-1$, then $(wu)(I)=w(u(I))=w(I)=I'$ and $\sgn(wu)=\sgn(w)\sgn(u)=1$, so $wu\in W$ sends $I$ to $I'$, and hence $e\equiv_\D e'$. Suppose now that $I$ is even-paired, and choose one representative $B_1,\ldots,B_r$ from each paired pair of $I$. Then $B_1\sqcup\cdots\sqcup B_r=\{\varepsilon_1 1,\ldots,\varepsilon_n n\}$ with $\varepsilon_i\in\{\pm 1\}$ for each $i\in[n]$, and $\pi(I)=\varepsilon_1\cdots\varepsilon_n$. For any $w'\in\tilde{W}$, writing $w'(i)=\eta_i j_i$ with $\eta_i\in\{\pm 1\}$ and $j_i\in[n]$, we have $\sgn(w')=\eta_1\cdots\eta_n$ and $w'(B_1)\sqcup\cdots\sqcup w'(B_r)=\{w'(\varepsilon_1 1),\ldots,w'(\varepsilon_n n)\}=\{(\varepsilon_1\eta_1)j_1,\ldots,(\varepsilon_n\eta_n)j_n\}$. Since $\{j_1,\ldots,j_n\}=[n]$, we obtain $\pi(w'(I))=\varepsilon_1\eta_1\cdots\varepsilon_n\eta_n=(\varepsilon_1\cdots\varepsilon_n)(\eta_1\cdots\eta_n)=\pi(I)\sgn(w')$. In particular, if $e\equiv_\D e'$ then $I'=w'(I)$ for some $w'\in W=\ker(\sgn)$, forcing $\pi(I')=\pi(I)$; conversely, if $\pi(I')=\pi(I)$, then our element $w\in\tilde{W}$ satisfying $w(I)=I'$ obeys $\pi(I)\sgn(w)=\pi(I')=\pi(I)$, so $\sgn(w)=1$, hence $w\in W$ and $e\equiv_\D e'$.
\end{proof}

\begin{exm}
For $W=\sym_2^\Drm$, the $4$ idempotents form $4$ $\D$-classes because the two even-paired partitions $\{\{1,2\},\{-1,-2\}\}$ and $\{\{1,-2\},\{-1,2\}\}$ have opposite sign parities $\pi(I)=1$ and $-1$, respectively, giving $|U_{\sym_2^\Drm}|=4+2+2+1=9$. For $W=\sym_3^\Drm$, no $\Drm_3$-partition is even-paired, and the $15$ idempotents form $5$ $\D$-classes with $|U_{\sym_3^\Drm}|=131$.
\end{exm}

\begin{rem}
By Subsection~\ref{057} and Corollary~\ref{056}, if $\ring$ is a field with $\chr(\ring)\nmid 2^{n-1}n!$, then $\ring\langle U_W\rangle$ is semisimple, and so is $HU_W(\bar{p},\bar{q})$ whenever the parameters $p_r$ admit conjugation-invariant square roots in $\ring^\times$. In contrast with types $\Arm_{n-1}$ and $\Brm_n$, establishing split semisimplicity over a non-algebraically closed field $\ring$ reduces, by Theorem~\ref{090}, to determining whether $\ring$ is a splitting field for the subgroups $K_e$ arising from non-even-paired $\Drm_n$-partitions.
\end{rem}

\subsection{Type $\Irm_2(m)$}\label{111}

For $m\geq3$, let $W=\langle s,t\mid s^2=t^2=(st)^m=1\rangle$ be the dihedral group of type $\Irm_2(m)$ with $|W|=2m$. Setting $\rho=st$, we have $\rho^m=1$, $s\rho s=\rho^{-1}$, and $t=\rho^{-1}s$. For each $k\in\ZZ$, define $r_k:=\rho^k s$. Since $\rho^j s\rho^{-j}=\rho^{2j}s$, $\rho^j t\rho^{-j}=\rho^{2j-1}s$, and $s(\rho^k s)s=\rho^{-k}s$, the set of reflections $R$ of $W$ consists of the $m$ distinct elements $r_k$ with $k\in[m-1]_0$. Moreover, for all $i,j\in\ZZ$, these reflections satisfy $r_ir_j=\rho^{i-j}$, $\rho r_i\rho^{-1}=r_{i+2}$, and $sr_is=r_{-i}$. For each divisor $d\mid m$ and each $a\in[d-1]_0$, consider the subgroup $W_{d,a}:=\langle\rho^d,r_a\rangle\subseteq W$. Since $r_a^2=1$ and $\rho^{kd}r_a=r_{a+kd}=r_a\rho^{-kd}$ for all $k\in\ZZ$, the elements of $W_{d,a}$ are precisely $\rho^{kd}$ and $r_{a+kd}$ with $k\in[\frac{m}{d}-1]_0$. In particular, $|W_{d,a}|=2\frac{m}{d}$. Note that $W_{m,a}=\{1,r_a\}$ and $W_{1,0}=W$.

\begin{pro}\label{097}
The map $e\mapsto W_e$ is a bijection between $P_W$ and the set consisting of the trivial subgroup $\{1\}$ together with the subgroups $W_{d,a}$, where $d\mid m$ and $a\in[d-1]_0$. In particular,\[|P_W|=1+\sigma_1(m)\quad\text{and}\quad|U_W|=2m+\sigma_2(m),\quad\text{where}\quad\sigma_k(m)=\sum_{d\mid m}d^k.\]
\end{pro}
\begin{proof}
By Lemma~\ref{013}, and the same argument as in the proof of Proposition~\ref{029}, the map $e\mapsto W_e$ is a bijection between $P_W$ and the set of reflection subgroups of $W$. Clearly $\{1\}$ is the trivial reflection subgroup. For every $d\mid m$ and $a\in[d-1]_0$, the subgroup $W_{d,a}$ is a reflection subgroup. Indeed, if $d=m$ then $W_{m,a}=\langle r_a\rangle$, while if $d<m$ then $r_{a+d}r_a=\rho^d$ implies $W_{d,a}=\langle r_a,r_{a+d}\rangle$. Conversely, let $W'$ be a non-trivial reflection subgroup of $W$. Since $W'\cap\langle\rho\rangle$ is a subgroup of the cyclic group $\langle\rho\rangle$ of order $m$, there exists a unique divisor $d\mid m$ such that $W'\cap\langle\rho\rangle=\langle\rho^d\rangle$. As $W'\neq\{1\}$ is generated by reflections, it contains some reflection $r_c$. Letting $a\in[d-1]_0$ be the remainder of $c$ modulo $d$, we have $r_a=\rho^{a-c}r_c\in W'$ because $\rho^d\in W'$. Thus $W_{d,a}=\langle\rho^d,r_a\rangle\subseteq W'$. On the other hand, any reflection $r_b\in W'$ satisfies $\rho^{b-a}=r_br_a\in W'\cap\langle\rho\rangle=\langle\rho^d\rangle$, so $b\equiv a\pmod{d}$ and hence $r_b=\rho^{b-a}r_a\in W_{d,a}$. Since $W'$ is generated by its reflections, we conclude that $W'=W_{d,a}$. Moreover, if $W_{d,a}=W_{d',a'}$, comparing orders gives $2\frac{m}{d}=2\frac{m}{d'}$, so $d=d'$, and then $r_{a'}\in W_{d,a}$ forces $a'\equiv a\pmod{d}$, whence $a=a'$ as $a,a'\in[d-1]_0$. 

Counting all reflection subgroups gives $|P_W|=1+\sum_{d\mid m}d=1+\sigma_1(m)$. Finally, since $[W:\{1\}]=2m$ and $[W:W_{d,a}]=d$ for each of the $d$ subgroups corresponding to $d\mid m$, Corollary~\ref{017} yields\[|U_W|=\sum_{e\in P_W}[W:W_e]=[W:\{1\}]+\sum_{d\mid m}\sum_{a=0}^{d-1}[W:W_{d,a}]=2m+\sum_{d\mid m}d^2=2m+\sigma_2(m).\]
\end{proof}

\begin{thm}\label{098}
The $\D$-classes of $U_W$, the numbers $n_e=|\D_e\cap P_W|$, and the maximal subgroups $\Omega_e$ are classified as follows:
\begin{enumerate}
\item\label{092}The idempotent $e=1$, with $W_e=\{1\}$, determines a single $\D$-class with $n_e=1$ and $\Omega_e=W$.
\item\label{100}For each odd divisor $d\mid m$, the idempotents $e\in P_W$ with $W_e=W_{d,a}$ for $a\in[d-1]_0$ form the set of idempotents of a single $\D$-class, with $n_e=d$ and $\Omega_e=\{1\}$.
\item\label{101}For each even divisor $d\mid m$, the idempotents $e\in P_W$ with $W_e=W_{d,a}$ for $a\in[d-1]_0$ form the sets of idempotents of two $\D$-classes, according to the parity of $a$, each with $n_e=\frac{d}{2}$ and $\Omega_e\simeq\ZZ/2\ZZ$.
\end{enumerate}
\end{thm}
\begin{proof}
Since $W_{ueu^{-1}}=uW_eu^{-1}$ for all $u\in W$ and $e\mapsto W_e$ is bijective by Proposition~\ref{097}, Proposition~\ref{018} implies that two idempotents $e,e'\in P_W$ lie in the same $\D$-class if and only if $W_e$ and $W_{e'}$ are conjugate in $W$. By Subsection~\ref{057} and Corollary~\ref{045}, we have $n_e=|\D_e\cap P_W|=[W:N_W(W_e)]$ and $\Omega_e\simeq N_W(W_e)/W_e$. In particular, for $e=1$ we have $W_1=\{1\}$ and $N_W(\{1\})=W$, so $n_1=[W:W]=1$ and $\Omega_1=\{x\in W\mid N^{_S}(x)\cap\{1\}=\emptyset\}=W$, which gives~\eqref{092}.

For $W_e=W_{d,a}$ with $d\mid m$ and $a\in[d-1]_0$, let $\bar{k}\in[d-1]_0$ denote the remainder of $k\in\ZZ$ modulo $d$. Since $\rho\rho^d\rho^{-1}=\rho^d$, $s\rho^ds=\rho^{-d}$, $\rho r_a\rho^{-1}=r_{a+2}$, and $sr_as=r_{-a}$, and since $r_k=\rho^{k-\bar{k}}r_{\bar{k}}$ with $\rho^{k-\bar{k}}\in\langle\rho^d\rangle$, we obtain\[\rho W_{d,a}\rho^{-1}=\langle\rho^d,r_{a+2}\rangle=W_{d,\overline{a+2}}\qquad\text{and}\qquad sW_{d,a}s=\langle\rho^{-d},r_{-a}\rangle=W_{d,\overline{-a}}.\]Since conjugation preserves subgroup orders and, by Proposition~\ref{097}, the subgroups $W_{d,b}$ with $b\in[d-1]_0$ are the only reflection subgroups of $W$ of order $2\frac{m}{d}$, every conjugate of $W_{d,a}$ in $W$ belongs to $\{W_{d,b}\mid b\in[d-1]_0\}$. If $d$ is odd, then for any $a,b\in[d-1]_0$, taking $j=(b-a)\frac{d+1}{2}\in\ZZ$ gives $a+2j=b+(b-a)d\equiv b\pmod{d}$, whence $\rho^j W_{d,a}\rho^{-j}=W_{d,\overline{a+2j}}=W_{d,b}$. Hence, the $d$ subgroups $W_{d,a}$ with $a\in[d-1]_0$ form a single conjugacy class in $W$. Consequently, the corresponding idempotents form the set of idempotents of a single $\D$-class with $n_e=d$, which gives $|N_W(W_{d,a})|=|W|/n_e=2\frac{m}{d}=|W_{d,a}|$, so $N_W(W_{d,a})=W_{d,a}$ and $\Omega_e=\{1\}$, which proves~\eqref{100}.

If $d$ is even, then $d\mid(k-\bar{k})$ implies that $\bar{k}$ has the same parity as $k$ for all $k\in\ZZ$. In particular, $\overline{a+2}$ and $\overline{-a}$ have the same parity as $a$. Since $\rho$ and $s$ generate $W$, conjugation by any element of $W$ preserves the parity of $a$. Conversely, if $a,b\in[d-1]_0$ have the same parity, then $b-a=2j$ for some $j\in\ZZ$, so $\rho^j W_{d,a}\rho^{-j}=W_{d,\overline{a+2j}}=W_{d,b}$. Thus $\{W_{d,a}\mid a\in[d-1]_0\}$ splits into two conjugacy classes of size $\frac{d}{2}$ according to the parity of $a$, and the corresponding idempotents form the sets of idempotents of two $\D$-classes, each with $n_e=\frac{d}{2}$. In each case, $|N_W(W_{d,a})|=|W|/n_e=4\frac{m}{d}=2|W_{d,a}|$, so $\Omega_e\simeq N_W(W_{d,a})/W_{d,a}\simeq\ZZ/2\ZZ$, which proves~\eqref{101}.
\end{proof}

\begin{exm}
For $m=3$ and $m=4$, Proposition~\ref{097} recovers the values $|P_{\Irm_2(3)}|=5$, $|U_{\Irm_2(3)}|=16$ in type $\Arm_2$, and $|P_{\Irm_2(4)}|=8$, $|U_{\Irm_2(4)}|=29$ in type $\Brm_2$. For $m=5$, the divisors are $1$ and $5$, giving $|P_{\Irm_2(5)}|=7$, $|U_{\Irm_2(5)}|=36$, and $3$ $\D$-classes with $(n_e,|\Omega_e|)\in\{(1,10),(5,1),(1,1)\}$. For $m=6$, corresponding to type $\Grm_2$, the divisors are $1,2,3,6$, giving $|P_{\Irm_2(6)}|=13$, $|U_{\Irm_2(6)}|=62$, and $7$ $\D$-classes: one for $W_e=\{1\}$ with $(n_e,|\Omega_e|)=(1,12)$, one for each odd divisor $d=1,3$ with $(n_e,|\Omega_e|)=(1,1)$ and $(3,1)$, two for $d=2$ with $(n_e,|\Omega_e|)=(1,2)$, and two for $d=6$ with $(n_e,|\Omega_e|)=(3,2)$.
\end{exm}

\begin{crl}\label{099}
Let $\ring$ be a field with $\chr(\ring)\nmid 2m$, and let $\zeta$ be a primitive $m$-th root of unity in an algebraic closure $\bar{\ring}$ of $\ring$. If $\zeta+\zeta^{-1}\in\ring$, then $\ring\langle U_W\rangle$ is split semisimple over $\ring$. The same holds for $HU_W(\bar{p},\bar{q})$ whenever the parameters $p_r$ admit conjugation-invariant square roots in $\ring^\times$.
\end{crl}
\begin{proof}
Since $\chr(\ring)\nmid 2m$, each $\ring\langle\Omega_e\rangle$ is semisimple by Maschke's theorem, and by Subsection~\ref{057} it suffices to check that $\ring$ is a splitting field for every $\Omega_e$. By Theorem~\ref{098}, each $\Omega_e$ is $\{1\}$, $\ZZ/2\ZZ$, or $W$. Since $\chr(\ring)\neq 2$, we have $\ring\langle\{1\}\rangle\simeq\ring$ and $\ring\langle\ZZ/2\ZZ\rangle\simeq\ring\oplus\ring$, both of which are split semisimple. For $W$, set $c_j=\zeta^j+\zeta^{-j}$ for $j\geq 0$. From $c_0=2$, $c_1=\zeta+\zeta^{-1}\in\ring$, and the recurrence $c_{j+1}=c_1c_j-c_{j-1}$, we have $c_j\in\ring$ for all $j\geq 0$. For each $1\leq j<m/2$, we set\[A_j=\begin{pmatrix}0&-1\\1&c_j\end{pmatrix}\qquad\text{and}\qquad B=\begin{pmatrix}0&1\\1&0\end{pmatrix}.\]Note that $B^2=I_2$ and $BA_jB=A_j^{-1}$, and $A_j$ has characteristic polynomial $\lambda^2-c_j\lambda+1=(\lambda-\zeta^j)(\lambda-\zeta^{-j})$. Since $0<2j<m$, the eigenvalues $\zeta^j$ and $\zeta^{-j}$ are distinct $m$-th roots of unity in $\bar{\ring}$, so $A_j$ is diagonalizable over $\bar{\ring}$ with $A_j^m=I_2$. Because $W=\langle\rho,s\mid \rho^m=s^2=1,\; s\rho s=\rho^{-1}\rangle$, the assignment $\rho\mapsto A_j$ and $s\mapsto B$ defines a $2$-dimensional representation of $W$ over $\ring$. Over $\bar{\ring}$, any $1$-dimensional $A_j$-invariant subspace is one of the two eigenspaces $E_{\pm}:=\ker(A_j-\zeta^{\pm j}I_2)$. Since $A_jB=BA_j^{-1}$ and $B^2=I_2$, every $v\in E_+$ satisfies $A_j(Bv)=BA_j^{-1}v=\zeta^{-j}Bv$, so $B(E_+)=E_-$ and $B(E_-)=E_+$. Thus no $1$-dimensional subspace of $\bar{\ring}^2$ is invariant under both $A_j$ and $B$, which proves that these representations are absolutely irreducible. Moreover, for $1\leq j<k<m/2$ we have\[\tr(A_j)-\tr(A_k)=c_j-c_k=(\zeta^j-\zeta^k)(1-\zeta^{-(j+k)})\neq 0,\]since $0<k-j<m$ and $0<j+k<m$, and $\zeta$ has order $m$. Hence these representations are pairwise non-isomorphic. On the other hand, since $\chr(\ring)\neq2$, sending $s$ and $t$ to $\{\pm 1\}\subseteq\ring^\times$ with $(st)^m=1$ yields $2$ distinct $1$-dimensional representations when $m$ is odd and $4$ when $m$ is even, all of which are absolutely irreducible. The squares of the degrees of these pairwise non-isomorphic absolutely irreducible representations sum to $2\cdot1^2+\frac{m-1}{2}\cdot2^2=2m$ if $m$ is odd and to $4\cdot 1^2+\frac{m-2}{2}\cdot 2^2=2m$ if $m$ is even. Since $\dim_\ring(\ring\langle W\rangle)=|W|=2m$, Artin--Wedderburn's theorem implies that $\ring\langle W\rangle$ is split semisimple over $\ring$. Therefore $\ring\langle U_W\rangle$ is split semisimple. The statement for $HU_W(\bar{p},\bar{q})$ follows from Corollary~\ref{056}.
\end{proof}

\subsubsection*{Acknowledgements}
The author acknowledges the financial support of DIDULS/ULS, through the project PR2553853.

Google Gemini 4 was used to assist with improving proofs, refining the text, and revising the manuscript. All generated output was reviewed, verified, and edited as needed, and full responsibility for the content of the manuscript remains with the author.

The author also thanks J. Juyumaya for useful comments on an earlier version of this manuscript.

\bibliographystyle{plainurl}
\bibliography{bibtex.bib}

\end{document}